\RequirePackage{fix-cm}
\documentclass[envcountsame,smallextended]{svjour3}
\smartqed

\usepackage{amsthm}

\usepackage[numbers,sort&compress]{natbib}

\usepackage{amsmath}
\usepackage{amsfonts}
\usepackage{amssymb}
\usepackage{enumitem}
\usepackage{graphicx}
\usepackage{subcaption}
\usepackage{tikz}
\usetikzlibrary{arrows.meta, positioning}
\usepackage{pgfplots}
\usetikzlibrary{patterns}
\usepgfplotslibrary{groupplots}
\pgfplotsset{compat=1.18}
\usepackage{multicol}
\usepackage{hyperref}
\usepackage{xcolor}
\usepackage{cancel}
\usepackage[normalem]{ulem}
\usepackage{orcidlink}
\usepackage[active]{srcltx}

\numberwithin{equation}{section}

\usepackage{algorithm}%
\usepackage{algorithmicx}%
\usepackage{algpseudocode}%
\usepackage[a4paper, total={15cm, 23cm},left=2.2cm,right=2.2cm,bottom=3cm,top=3cm]{geometry}
\usepackage{booktabs}
\usepackage{siunitx}

\newcommand\R{\mathbb{R}}
\newcommand\Rinf{\overline{\mathbb{R}}}
\newcommand{\inter}[1]{\mathop{\mathbf{int}\left(#1\right)}\displaylimits}
\newcommand{\cl}[1]{\mathop{\mathbf{cl}\left(#1\right)}\displaylimits}
\newcommand{\dom}[1]{\mathop{\mathbf{dom}\left(#1\right)}\displaylimits}

\newcommand{\dist}{\mathop{\mathbf{dist}}\displaylimits}
\newcommand{\rank}{\mathop{\mathbf{rank}}\displaylimits}

\newcommand\gf{\varphi} 
\newcommand\gh{\psi} 

\newcommand\ov[1]{\overline{#1}}

\newcommand{\inner}[2]{\left\langle #1,#2\right\rangle}
\newcommand{\prox}{\operatorname{prox}}

\newcommand{\conv}[1]{\mathop{\mathbf{conv}(#1)}\displaylimits}
\newcommand{\Tmap}{T_{h/\gamma}^{f,g}}
\newcommand{\BFBE}{\varphi_{h/\gamma}^{f,g}}
\newcommand{\Qmap}{Q_{h/\gamma}^{f}}
\newcommand{\id}{\operatorname{Id}}
\newcommand{\range}{\mathop{\mathbf{range}}\displaylimits}
\renewcommand{\ker}{\mathop{\mathbf{ker}}\displaylimits}
\renewcommand{\det}{\mathop{\mathbf{det}}\displaylimits}
\renewcommand{\dim}{\mathop{\mathbf{dim}}\displaylimits}
\newcommand{\spann}{\mathop{\mathbf{span}}\displaylimits}

\renewcommand{\max}{\mathop{\mathbf{max}}\displaylimits}
\renewcommand{\min}{\mathop{\mathbf{min}}\displaylimits}
\renewcommand{\sup}{\mathop{\mathbf{sup}}\displaylimits}
\renewcommand{\inf}{\mathop{\mathbf{inf}}\displaylimits}
\renewcommand{\lim}{\mathop{\mathbf{lim}}\displaylimits}
\newcommand{\argmin}{\mathop{\mathbf{argmin}}\displaylimits}
\newcommand{\argmax}{\mathop{\mathbf{argmax}}\displaylimits}
\renewcommand{\liminf}{\mathop{\mathbf{liminf}}\displaylimits}

\journalname{}

\begin{document}

\title{Differentiability of the Bregman Forward--Backward Envelope Beyond Nonsingular Curvature
}


\author{Alireza Kabgani\,\orcidlink{0000-0001-6554-6969}
\and Masoud Ahookhosh\,\orcidlink{0000-0003-4206-9789}
}
\authorrunning{A. Kabgani, M. Ahookhosh}

\institute{
A. Kabgani  \at
              Department of Mathematics, University of Antwerp, Antwerp, Belgium. 
              \email{alireza.kabgani@uantwerp.be}
\\
    M. Ahookhosh \at
Department of Electrical Engineering (ESAT-STADIUS), KU Leuven, Leuven, Belgium.
\email{masoud.ahookhosh@kuleuven.be}          
}

\date{Received: date / Accepted: date}

\maketitle

\vspace{-2mm}
\begin{abstract}
We study differentiability and regularity of the Bregman forward--backward envelope (BFBE), which includes the Bregman--Moreau envelope, when its curvature matrix may be singular and the forward--backward mapping may be set-valued. Under local well-posedness, we show that differentiability of the BFBE is equivalent to uniqueness of the forward--backward solutions projected onto the range of the curvature matrix. Under a constant-rank assumption, we identify the projected solution with the gradient of a restricted Fenchel conjugate and establish regularity equivalences between the BFBE and the projected mapping. We illustrate these results through Kullback--Leibler inverse problems, Poisson image denoising, D-optimal experimental design, and optimization problems with quartic and separable power kernels. Finally, using an exact decrease identity, we extend the Bregman forward--backward linesearch method BELLA to the boundary step-size and establish criticality of forward--backward limit points associated with interior accumulation points of the iterates, without requiring differentiability of the BFBE or nonsingularity of the curvature matrix. To the best of our knowledge, this is the first analysis of the BFBE under singular curvature and the first convergence analysis of BELLA at the boundary step size.


\end{abstract}

\vspace{-4mm}
\section{Introduction}\label{intro}
Many problems in signal and image processing, inverse problems, statistics, and machine learning can be written as the composite minimization problem
\begin{equation}\label{eq:problem}
\min_{x\in\cl C}\ \gf(x):=f(x)+g(x),
\end{equation}
where $f,g,h:\R^n\to\Rinf$, $f$ is smooth on $C$, $g$ is nonsmooth and possibly nonconvex, and $C:=\inter{\dom h}$ is the nonempty interior of the domain of a kernel function $h$ that is differentiable on $C$ and adapted to the geometry of $f$.
An important setting for this problem is relative smoothness. Given a Legendre kernel $h$, the function $f$ is called $L_f$-smooth relative to $h$ if, for some $L_f\ge0$, $L_fh-f$ is convex on $C$. The Bregman distance associated with $h$ is defined by
\begin{equation}\label{eq:bregman-distance}
D_h(z,x):=h(z)-h(x)-\inner{\nabla h(x)}{z-x},\quad z\in\R^n,\ x\in C.
\end{equation}
When $f,h\in\mathcal C^2(C)$, relative smoothness is equivalent to the Hessian inequality $\nabla^2f(x)\preceq L_f\nabla^2h(x)$ for every $x\in C$.

Relative smoothness replaces the global Lipschitz continuity of $\nabla f$ by a descent lemma adapted to the geometry of $h$ \cite{BauschkeBolteTeboulle2017,LuFreundNesterov2018}, and extends to nonconvex problems \cite{BolteSabachTeboulleVaisbourd2018}. It covers objectives whose curvature blows up at the boundary of $\dom h$ or grows polynomially, such as Kullback--Leibler and Poisson models with entropy or Burg kernels \cite{BauschkeBolteTeboulle2017,Bertero2009Poisson}, quartic objectives in phase retrieval and quadratic inverse problems \cite{BolteSabachTeboulleVaisbourd2018}, low-rank matrix factorization \cite{Dragomir2021quartic,Mukkamala2020convex}, and D-optimal experimental design \cite{LuFreundNesterov2018}. Multi-block variants, with block-dependent kernels, are tailored to matrix and tensor factorization, including orthogonal nonnegative matrix factorization \cite{Ahookhosh2021multiblock}, symmetric nonnegative matrix tri-factorization \cite{Ahookhosh2021inertial}, and block majorization--minimization with extrapolation \cite{Hien2022block}; relatively smooth finite-sum models with nonconvex regularizers arise in learning \cite{Latafat2022Finito}.
Bregman distances lead to a broad family of algorithms for \eqref{eq:problem}; see \cite{Teboulle2018simplified} for a unified view. Starting from the Bregman proximal point method \cite{ChenTeboulle1993,Kiwiel1997}, it includes the Bregman proximal gradient method \cite{BauschkeBolteTeboulle2017,BolteSabachTeboulleVaisbourd2018} with its linear convergence analysis \cite{Bauschke2019linear}, accelerated \cite{HanzelyRichtarikXiao2021} and inertial \cite{Mukkamala2020convex} variants, multi-block alternating schemes \cite{Ahookhosh2021multiblock,Ahookhosh2021inertial,Hien2022block}, incremental methods for finite sums \cite{Latafat2022Finito}, and linesearch methods with quasi-Newton directions \cite{Ahookhosh21}.

The last class rests on an envelope function. For $\gamma>0$ and $x\in C$, the Bregman forward--backward mapping and the Bregman forward--backward envelope (BFBE) are
\begin{align}
\Tmap(x)&:=\argmin_{z\in\R^n}\left\{f(x)+\inner{\nabla f(x)}{z-x}+g(z)+\frac1\gamma D_h(z,x)\right\},\label{eq:bf-map}\\
\BFBE(x)&:=\inf_{z\in\R^n}\left\{f(x)+\inner{\nabla f(x)}{z-x}+g(z)+\frac1\gamma D_h(z,x)\right\}.\label{eq:bfbe}
\end{align}
They extend their Euclidean counterparts \cite{patrinos2013proximal,Stella17,Themelis18,kabgani2025fundamental} to the relatively smooth setting \cite{Ahookhosh21}. The theory of Section~\ref{sec:differentiability} holds for every $\gamma>0$ under Assumption~\ref{ass:local}, without relative smoothness or convexity of $h$; relative smoothness enters only in Sections~\ref{sec:classes-examples} and~\ref{sec:BELLA} to identify problem classes and admissible step sizes.
For a proper lsc function $\psi$, a Legendre kernel $\widetilde h$, and $x\in\inter{\dom{\widetilde h}}$, the Bregman proximal mapping and Bregman--Moreau envelope are
\[
\prox_{\psi}^{\widetilde h}(x):=\argmin_{z\in\R^n}\{\psi(z)+D_{\widetilde h}(z,x)\},
\quad
\psi^{\widetilde h}(x):=\inf_{z\in\R^n}\{\psi(z)+D_{\widetilde h}(z,x)\}.
\]
Under the assumptions of \cite[Theorem~4.1]{Ahookhosh21} and $\gamma L_f<1$,
\begin{equation}\label{eq:hhat}
\widehat h_\gamma:=\frac1\gamma h-f
\end{equation}
is a Legendre kernel, and
\begin{equation}\label{eq:bregman-moreau-equivalence}
\Tmap=\prox_{\varphi}^{\widehat h_\gamma},
\quad
\BFBE=\varphi^{\widehat h_\gamma}.
\end{equation}
In this regime \cite[Propositions~4.2 and~4.3]{Ahookhosh21}, the BFBE is a continuous lower bound of $\varphi$ on $C$ with the same infimum and minimizers. BELLA minimizes it by a linesearch safeguarded by the forward--backward step and, under further local conditions, converges superlinearly to possibly nonisolated local minima \cite{Ahookhosh21}. For $f\equiv0$, they reduce to the Bregman proximal mapping and the Bregman--Moreau envelope of $g$; see Remark~\ref{rem:bregman-moreau}.

Fast methods of this kind rely on first- and second-order properties of the envelope, whose differentiability and regularity have been studied from several viewpoints \cite{Moreau65,Poliquin96,Chen2012,Kabganidiff,Kabgani25itsdeal}. For Bregman--Moreau envelopes, \cite[Theorem~3.1]{Kan2012Moreau} gives directional derivative and Clarke subdifferential formulas for the negative envelope without positive definiteness of the kernel Hessian, and, under positive-definite kernel curvature, \cite[Corollary~3.1]{Kan2012Moreau} links continuous differentiability of the envelope to single-valuedness of the proximal mapping. Related work covers Bregman--Moreau regularization, relative prox-regularity, and domain-aware Bregman operators \cite{Bauschke2018Regularizing,Laude2020Bregman,ThemelisWang2025,wang2026bregman}. For the BFBE, \cite{Ahookhosh21} proves continuous differentiability near nondegenerate fixed points under $\nabla^2h\succ0$ and prox-regularity of $g$.

For $f,h$ of class $\mathcal C^2$ on the relevant open set, the curvature matrix governing BFBE differentiability is
\begin{equation}\label{eq:Q}
\Qmap(x):=\frac1\gamma\nabla^2h(x)-\nabla^2f(x).
\end{equation}
Relative smoothness gives $\nabla^2f(x)\preceq L_f\nabla^2h(x)$, so, when $\nabla^2h(x)\succ0$ and $\gamma L_f<1$,
\begin{equation}\label{eq:Q-positive}
\Qmap(x)\succeq\left(\frac1\gamma-L_f\right)\nabla^2h(x)\succ0.
\end{equation}
Under local well-posedness, nonsingularity of $\Qmap(x)$ makes differentiability of the BFBE equivalent to uniqueness of the forward--backward solution.

The matrix $\Qmap(x)$ can become singular in two natural ways. First, if $L_f>0$, then at the boundary step size $\gamma=1/L_f$ the lower bound in \eqref{eq:Q-positive} degenerates even when $\nabla^2h(x)\succ0$. Whether singularity actually occurs depends on the model, and we characterize it for Kullback--Leibler inverse problems, Poisson denoising, and D-optimal design in Section~\ref{sec:classes-examples}. Second, a Legendre kernel may have a singular Hessian at interior points. For homogeneous quartic problems and suitable separable power models, $\Qmap$ is then singular even when $\gamma L_f<1$, and the forward--backward mapping at the origin may be the whole unit sphere while the BFBE remains differentiable there (Proposition~\ref{prop:quartic-singular}). The main question of this paper is therefore what notion of uniqueness replaces ordinary single-valuedness when the curvature matrix is singular.

Under Assumption~\ref{ass:local}, a compact reduction shows that $-\BFBE$ is lower-$\mathcal C^1$, and \cite[Theorem~10.31]{Rockafellar09} gives
\begin{equation}\label{eq:intro-directional}
(\BFBE)'(x;d)=\min_{z\in\Tmap(x)}\inner{\Qmap(x)(x-z)}{d}.
\end{equation}
We show that the BFBE is differentiable at $x$ if and only if the vectors $\Qmap(x)(x-z)$, $z\in\Tmap(x)$, coincide, that is,
\begin{equation}\label{eq:intro-kernel}
\Tmap(x)-\Tmap(x)\subseteq\ker\Qmap(x);
\end{equation}
equivalently, the orthogonal projection of $\Tmap(x)$ onto $\range\Qmap(x)$ is a singleton. When $\Qmap$ has locally constant rank, this projected solution is the intrinsic gradient of a restricted conjugate function on the local image of $\gamma^{-1}\nabla h-\nabla f$. This connects with recent regularity results for generalized proximal mappings and conjugates \cite{Oikonomidis2026Regularity}, except that here the full mapping $\Tmap$ may remain set-valued.

\vspace{-4mm}
\subsection{{\bf Contributions}}
The main contributions of this paper are as follows.
\begin{enumerate}[label=\textnormal{(\roman*)},leftmargin=*]
\item \textbf{Exact differentiability characterization.}
For every $\gamma>0$, under local well-posedness, we show that $\BFBE$ is differentiable at $x$ if and only if any two forward--backward solutions differ by a vector in $\ker\Qmap(x)$, that is, if and only if the orthogonal projection of $\Tmap(x)$ onto $\range\Qmap(x)$ is a singleton (Theorem~\ref{thm:pointwise-diff}). We also express the limiting, Bouligand, and Clarke subdifferentials of $\BFBE$ through these active gradients (Theorem~\ref{thm:directional}), show that the regular subdifferential is nonempty only at points of differentiability, and show that differentiability on an open set is equivalent to continuous differentiability (Theorem~\ref{thm:pointwise-diff}). When $\Qmap(x)$ is nonsingular, differentiability reduces to uniqueness of the forward--backward solution (Corollary~\ref{cor:projected}).

\item \textbf{Conjugate geometry and regularity.}
Without any rank condition, we express the Clarke subdifferential of $\BFBE$ through $\partial(g+\gamma^{-1}h)^*$ composed with $\gamma^{-1}\nabla h-\nabla f$, and show that only its projection onto $\range\Qmap(x)$ is determined by $\Tmap(x)$ (Proposition~\ref{prop:dual-factor}). When $\Qmap$ has locally constant rank, the restriction of $(g+\gamma^{-1}h)^*$ to the local image of $\gamma^{-1}\nabla h-\nabla f$ is differentiable exactly when the BFBE is, with intrinsic gradient equal to the projected solution $\Pi_\gamma$ (Theorem~\ref{thm:tangential-conjugate}). Under regularity assumptions on $\Qmap$, we relate local H\"older continuity and continuous differentiability of $\Pi_\gamma$ to $\mathcal C^{1,\alpha}_{\mathrm{loc}}$ and $\mathcal C^2$ regularity of $\BFBE$ (Theorem~\ref{thm:projected-regularity}), and Example~\ref{ex:variable-rank} shows why constant rank matters.

\item \textbf{Singular curvature in applications.}
We identify three sources of singular curvature: the boundary step size, coordinatewise exactness, and kernels with singular Hessians (Section~\ref{sec:classes-examples}). For Kullback--Leibler linear inverse problems, Poisson denoising, D-optimal experimental design, homogeneous quartic problems, and separable power kernels, we characterize the null space of $\Qmap$ explicitly. For the first three models, we show that the relative smoothness constants are sharp, characterize singularity at the boundary step size $\gamma=1/L_f$, and show that the rank of $\Qmap$ is constant on $C$, so that the results of Section~\ref{sec:differentiability} apply on all of $C$. For the last two, singular curvature appears even in the classical regime $\gamma L_f<1$.

\item \textbf{BELLA at the boundary step-size.}
We use the exact decrease identity $\BFBE(x)-\varphi(\ov x)=D_{\widehat h_\gamma}(\ov x,x)$, where $\ov x\in\Tmap(x)$, to extend BELLA \cite{Ahookhosh21} to the boundary step-size $\gamma L_f=1$ without imposing differentiability of the envelope or rank assumptions on $\Qmap$. Under the stated assumptions, we establish finite termination of each linesearch and show that if $(x^\star,\ov x^\star)$ is an accumulation point of $\{(x^k,\ov x^k)\}$ with $x^\star\in C$, then $\ov x^\star$ is a fixed point of $\Tmap$ and a critical point of $\varphi$ (Theorem~\ref{thm:BELLA-limit}).
\end{enumerate}

\subsection{{\bf Organization}}
Section~\ref{sec:preliminaries} introduces the preliminaries, the local well-posedness framework, and the conjugate representation of the BFBE. Section~\ref{sec:differentiability} characterizes differentiability of the BFBE through projected uniqueness, relates it to the conjugate of $g+\gamma^{-1}h$, and studies the regularity of the projected solution under constant rank. Section~\ref{sec:classes-examples} presents model examples of the rank regimes and applications to Kullback--Leibler inverse problems, Poisson denoising, D-optimal design, and quartic and power-kernel models. Section~\ref{sec:BELLA} extends BELLA to the boundary step size. Section~\ref{sec:conclusion} concludes the paper, and Appendix~\ref{app:proofs} collects routine proofs.

\section{Preliminaries and local well-posedness}\label{sec:preliminaries}

Throughout, $\R^n$ is equipped with the Euclidean inner product $\inner{\cdot}{\cdot}$ and norm $\|\cdot\|$, $e_1,\dots,e_n$ is its standard basis, and $\mathbb S^{n-1}$ is its unit sphere. We write $\R^n_+$ and $\R^n_{++}$ for the sets of vectors in $\R^n$ with nonnegative and positive components, respectively.
For $S\subseteq\R^n$, $\inter{S}$, $\cl{S}$, $\conv{S}$, and $\spann(S)$ denote its interior, closure, convex hull, and linear span, respectively. Moreover, $\dist(x,S):=\inf_{y\in S}\|y-x\|$, and $\delta_S$ is the indicator function of $S$, equal to $0$ on $S$ and $+\infty$ elsewhere.
A function $\gh:\R^n\to\Rinf:=\R\cup\{+\infty\}$ is proper if its effective domain $\dom{\gh}:=\{x:\gh(x)<+\infty\}$ is nonempty, and lower semicontinuous (lsc) if $\liminf_{x\to\ov{x}}\gh(x)\geq\gh(\ov{x})$ for every $\ov{x}\in\R^n$. It is level-bounded if $\{x:\gh(x)\leq\lambda\}$ is bounded for every $\lambda\in\R$, or equivalently, coercive if $\gh(x)\to+\infty$ as $\|x\|\to+\infty$. It is $1$-coercive if $\gh(x)/\|x\|\to+\infty$ as $\|x\|\to+\infty$.

The Fr\'echet and Mordukhovich subdifferentials of $\gh$ at $\ov x\in\dom\gh$ are defined, respectively, by
\[
\widehat\partial\gh(\ov x):=\left\{v\in\R^n\mid\liminf_{\substack{x\to\ov x\\x\neq\ov x}}\frac{\gh(x)-\gh(\ov x)-\inner{v}{x-\ov x}}{\|x-\ov x\|}\geq0\right\},
\]
\[
\partial\gh(\ov x):=\left\{v\in\R^n\mid\exists\,x^k\to\ov x,\ \gh(x^k)\to\gh(\ov x),\ v^k\to v,\ v^k\in\widehat\partial\gh(x^k)\right\}.
\]
If $\gh$ is locally Lipschitz on an open set $W\subseteq\R^n$, its Bouligand subdifferential at $\ov x\in W$ is
\[
\partial_B\gh(\ov x):=\left\{v\in\R^n\mid\exists\,x^k\to\ov x,\ \gh\text{ is differentiable at }x^k,\ \nabla\gh(x^k)\to v\right\},
\]
and its Clarke subdifferential is $\partial_C\gh(\ov x):=\conv{\partial_B\gh(\ov x)}=\conv{\partial\gh(\ov x)}$.
The Clarke directional derivative satisfies $\gh^\circ(\ov x;d)=\max\{\inner{v}{d}:v\in\partial_C\gh(\ov x)\}$ for every $d\in\R^n$, and $\gh$ is Clarke regular at $\ov x$ if the directional derivative $\gh'(\ov x;d)$ exists and equals $\gh^\circ(\ov x;d)$ for every $d\in\R^n$ \cite{Clarke90}.
Moreover, $\gh$ is strictly differentiable at $\ov x$ if and only if $\partial_C\gh(\ov x)$ is a singleton \cite[Theorem~9.18]{Rockafellar09}.
The function $\gh$ is called Hadamard directionally differentiable at $\ov x\in\dom\gh$ if, for every $d\in\R^n$, the limit
\[
\lim_{\substack{t\downarrow0\\d'\to d}}\frac{\gh(\ov x+td')-\gh(\ov x)}{t}
\]
exists and is finite. This limit is then equal to $\gh'(\ov x;d)$.
For $\alpha\in(0,1]$ and an open set $W\subseteq\R^n$, $\mathcal C^{0,\alpha}_{\mathrm{loc}}(W)$ is the class of locally $\alpha$-H\"older continuous mappings on $W$, and $\mathcal C^{1,\alpha}_{\mathrm{loc}}(W)$ is the class of $\mathcal C^1$ mappings on $W$ with derivative in $\mathcal C^{0,\alpha}_{\mathrm{loc}}(W)$. 

For a differentiable mapping $F$, $DF(x)$ denotes its derivative at $x$, and $DF(x)[d]$ is the value of this derivative in the direction $d$.
For a matrix $A$, $\range A$, $\ker A$, $\rank A$, and $A^\dagger$ denote its range, kernel, rank, and Moore--Penrose inverse, respectively, and $I$ is the identity matrix. For symmetric matrices $A$ and $B$, $A\succeq B$ (respectively, $A\succ B$) means that $A-B$ is positive semidefinite (respectively, positive definite), and $\lambda_{\max}(A)$ is the largest eigenvalue of $A$. For a subspace $S$, $S^\perp$ is its orthogonal complement and $P_S$ is the orthogonal projector onto $S$. If $A$ is symmetric, then $A^\dagger A=AA^\dagger=P_{\range A}$.

A proper lsc convex function $h:\R^n\to\Rinf$ is a Legendre kernel if $C:=\inter{\dom h}\neq\emptyset$, $h$ is differentiable and strictly convex on $C$, and $\|\nabla h(x^k)\|\to+\infty$ whenever a sequence $(x^k)$ in $C$ converges to a boundary point of $C$. Unlike \cite[Definition~2.1]{Ahookhosh21}, we do not require $h$ to be $1$-coercive. This includes the Burg kernel $h(x)=-\sum_{i=1}^n\log x_i$ used in Subsection~\ref{subsec:exact}, which is not $1$-coercive. The Hessian of a $\mathcal C^2$ Legendre kernel may be singular in $C$; for example, $h(x)=x^4$ satisfies $h''(0)=0$.  

Throughout the remainder of this section and Section~\ref{sec:differentiability}, $h$ need not be convex, and $D_h$ is given by \eqref{eq:bregman-distance}. Fix $\gamma>0$ and a nonempty open set $U\subseteq C:=\inter{\dom h}$ on which $f$ and $h$ are differentiable. For $x\in U$ and $z\in\R^n$, let
\begin{equation}\label{eq:model}
M_{\gamma}(z;x):=f(x)+\inner{\nabla f(x)}{z-x}+g(z)+\frac{1}{\gamma}D_h(z,x),
\end{equation}
so that $\Tmap(x)=\argmin_zM_\gamma(z;x)$ and $\BFBE(x)=\inf_zM_\gamma(z;x)$. 
Define
\begin{equation}\label{eq:a-psi-c}
a_\gamma(x):=\frac1\gamma\nabla h(x)-\nabla f(x),\quad
\psi_\gamma(z):=g(z)+\frac1\gamma h(z),
\end{equation}
\begin{equation}\label{eq:c}
c_\gamma(x):=\inner{a_\gamma(x)}{x}-\left(\frac1\gamma h(x)-f(x)\right).
\end{equation}
Expanding $D_h(z,x)$ in \eqref{eq:model} gives
\begin{equation}\label{eq:model-dual-form}
M_\gamma(z;x)=c_\gamma(x)+\psi_\gamma(z)-\inner{a_\gamma(x)}{z}.
\end{equation}
With the Fenchel conjugate $\psi_\gamma^*(u):=\sup_{z\in\R^n}\{\inner{u}{z}-\psi_\gamma(z)\}$, it follows that
\begin{equation}\label{eq:conjugate-representation}
\BFBE(x)=c_\gamma(x)-\psi_\gamma^*(a_\gamma(x)),
\end{equation}
\begin{equation}\label{eq:argmax-representation}
\Tmap(x)=\argmax_{z\in\R^n}\{\inner{a_\gamma(x)}{z}-\psi_\gamma(z)\}.
\end{equation}
These identities require neither convexity of $h$ nor convexity of $\psi_\gamma$. 

\begin{assumption}[Local regularity and well-posedness]\label{ass:local}
For $\gamma$ and $U$ fixed above, we assume that
\begin{enumerate}[label=(\textbf{\alph*}), font=\normalfont\bfseries, leftmargin=0.7cm]
\item $f,h\in\mathcal C^2(U)$;
\item $\dom g\cap\dom h\neq\emptyset$ and $\psi_\gamma$ is lsc;
\item\label{ass:local:b} $M_\gamma(z;x)$ is level-bounded in $z$ locally uniformly in $x\in U$, that is, for every $\ov x\in U$ and $\alpha\in\R$, there is a neighborhood $V\subseteq U$ of $\ov x$ such that $\bigcup_{x\in V}\{z:M_\gamma(z;x)\le\alpha\}$ is bounded \cite[Definition~1.16]{Rockafellar09}.
\end{enumerate}
\end{assumption}
Under Assumption~\ref{ass:local}, $M_\gamma(\cdot;x)$ is proper, lsc, and level-bounded for every $x\in U$. Thus $\BFBE(x)\in\R$ and $\Tmap(x)$ is nonempty and compact \cite[Theorem~1.9]{Rockafellar09}. 
Moreover, $a_\gamma$ and $c_\gamma$ are of class $\mathcal C^1$ on $U$ and, by \eqref{eq:Q} and the symmetry of $\Qmap(x)$,
\begin{equation}\label{eq:Da}
Da_\gamma(x)=\Qmap(x),\quad \nabla c_\gamma(x)=\Qmap(x)x,\quad\forall x\in U.
\end{equation}
Assumption~\ref{ass:local} is the standing assumption of Section~\ref{sec:differentiability}, and it is verified for each model in Section~\ref{sec:classes-examples}. It requires neither relative smoothness nor $\gamma L_f<1$.

Since $\psi_\gamma$ is only assumed to be lsc, joint continuity of $M_\gamma$ is not guaranteed. The following lemma provides a local representation of the BFBE as the minimum of a continuous function over a fixed compact set.
\begin{lemma}[Compact reduction]\label{lem:compact-reduction}
Suppose Assumption~\ref{ass:local} holds. For every $\ov x\in U$, there exist an open neighborhood $V\subseteq U$ of $\ov x$ and a nonempty compact set $S\subseteq\R^n\times\R$ such that
\begin{equation}\label{eq:compact-value}
\BFBE(x)=\min_{(z,s)\in S}\left\{c_\gamma(x)+s-\inner{a_\gamma(x)}{z}\right\},\quad\forall x\in V,
\end{equation}
and the minimum is attained exactly at the points $(z,\psi_\gamma(z))$ with $z\in\Tmap(x)$. Consequently, $\BFBE$ is continuous on $U$, and $\Tmap$ is locally bounded with closed graph relative to $U\times\R^n$.
\end{lemma}
\begin{proof}
Choose $z_0\in\dom{\psi_\gamma}$ and $\alpha>M_\gamma(z_0;\ov x)$. Since $M_\gamma(z_0;\cdot)$ is continuous on $U$, Assumption~\ref{ass:local}~\ref{ass:local:b} provides an open neighborhood $V$ of $\ov x$ with $\cl V\subseteq U$ compact and a closed ball $B$ such that $M_\gamma(z_0;x)\le\alpha$ and $\{z:M_\gamma(z;x)\le\alpha\}\subseteq B$ for every $x\in V$. By \eqref{eq:model-dual-form}, $M_\gamma(z;x)\le\alpha$ with $x\in V$ implies
\[
\psi_\gamma(z)\le\beta:=\max_{x\in\cl V,\,z\in B}\{\alpha-c_\gamma(x)+\inner{a_\gamma(x)}{z}\}.
\]
Set $S:=\{(z,s):z\in B,\ \psi_\gamma(z)\le s\le\beta\}$. This set is closed and bounded since $\psi_\gamma$ is lsc and bounded below on $B$. Moreover, $(z_0,\psi_\gamma(z_0))\in S$, so $S$ is nonempty and compact. Let $x\in V$. For every $(z,s)\in S$,
\[
c_\gamma(x)+s-\inner{a_\gamma(x)}{z}\ge M_\gamma(z;x)\ge\BFBE(x),
\]
with equality if and only if $s=\psi_\gamma(z)$ and $z\in\Tmap(x)$. If $z\in\Tmap(x)$, then $M_\gamma(z;x)\le M_\gamma(z_0;x)\le\alpha$, so $(z,\psi_\gamma(z))\in S$. This proves the first claim.

The function in braces in \eqref{eq:compact-value} is continuous in $(z,s,x)$ and $S$ is compact. Hence $\BFBE$ is continuous on $V$. Moreover, $\Tmap(x)\subseteq B$ for every $x\in V$, so $\Tmap$ is locally bounded. Finally, let $x_j\to x$ in $V$ and $z_j\in\Tmap(x_j)$ with $z_j\to z$. After passing to a subsequence, $(z_j,\psi_\gamma(z_j))\to(z,s)\in S$. By continuity, $(z,s)$ attains the minimum in \eqref{eq:compact-value} at $x$, and hence $z\in\Tmap(x)$.
\end{proof}

\section{Differentiability and regularity of the BFBE}\label{sec:differentiability}
In the classical BFBE setting, under positive definiteness of the curvature matrix $\Qmap$, continuous differentiability of the BFBE on an open set is equivalent to single-valuedness of the forward--backward mapping on that set; see \cite{Ahookhosh21} and \cite[Corollary~3.1]{Kan2012Moreau}. In this section, we establish an exact differentiability characterization without requiring nonsingularity, constant rank, or positive semidefiniteness of $\Qmap$. We then study the conjugate representation of this characterization and the relationship between the regularity of the BFBE and that of the projected forward--backward mapping.

\subsection{{\bf Differentiability and projected uniqueness}}\label{subsec:projected-uniqueness}
Under Assumption~\ref{ass:local}, for every $z\in\dom{\psi_\gamma}$, the map $M_\gamma(z;\cdot)$ is continuously differentiable on $U$. Direct differentiation gives
\begin{equation}\label{eq:model-x-gradient}
\nabla_x M_\gamma(z;x)=\nabla^2f(x)(z-x)+\frac{1}{\gamma}\nabla^2h(x)(x-z)=\Qmap(x)(x-z).
\end{equation}
For $x\in U$ and $z\in\Tmap(x)$, we call $\nabla_x M_\gamma(z;x)$ an active gradient of the BFBE at $x$. We define the active-gradient set by
\begin{equation}\label{eq:active-gradient}
\mathcal A_{h/\gamma}^{f,g}(x):=\left\{\Qmap(x)(x-z):z\in\Tmap(x)\right\}.
\end{equation}
Since $\Tmap(x)$ is nonempty and compact, so is $\mathcal A_{h/\gamma}^{f,g}(x)$.

\begin{theorem}[Danskin formula and subdifferentials]\label{thm:directional}
Suppose Assumption~\ref{ass:local} holds. Then $\BFBE$ is locally Lipschitz continuous and Hadamard directionally differentiable on $U$. For every $x\in U$ and $d\in\R^n$,
\begin{equation}\label{eq:directional-formula}
(\BFBE)'(x;d)=\min_{z\in\Tmap(x)}\inner{\Qmap(x)(x-z)}{d}=\min_{\zeta\in\mathcal A_{h/\gamma}^{f,g}(x)}\inner{\zeta}{d},
\end{equation}
and
\begin{equation}\label{eq:clarke-formula}
\partial\BFBE(x)=\partial_B\BFBE(x)\subseteq\mathcal A_{h/\gamma}^{f,g}(x),
\quad
\partial_C\BFBE(x)=\conv{\mathcal A_{h/\gamma}^{f,g}(x)}.
\end{equation}
\end{theorem}
\begin{proof}
Fix $\ov x\in U$ and let $V$ and $S$ be given by Lemma~\ref{lem:compact-reduction}. For every $x\in V$, we have
\[
-\BFBE(x)=\max_{(z,s)\in S}\{\inner{a_\gamma(x)}{z}-s-c_\gamma(x)\}.
\]
The functions in braces and their gradients $\Qmap(x)(z-x)$ with respect to $x$ are continuous in $(z,s,x)$. Since $S$ is compact, $-\BFBE$ is lower-$\mathcal C^1$ on $U$ in the sense of \cite[Definition~10.29]{Rockafellar09}. 
Moreover, the maximum is attained exactly at the points $(z,\psi_\gamma(z))$ with $z\in\Tmap(x)$.
Applying \cite[Theorem~10.31]{Rockafellar09} to $-\BFBE$ gives local Lipschitz continuity, Hadamard directional differentiability, and \eqref{eq:directional-formula}. The same theorem yields
\[
-\partial\BFBE(x)=\partial_B(-\BFBE)(x)\subseteq-\mathcal A_{h/\gamma}^{f,g}(x).
\]
Since $\partial_B(-\BFBE)(x)=-\partial_B\BFBE(x)$, we obtain
\[
\partial\BFBE(x)=\partial_B\BFBE(x)\subseteq\mathcal A_{h/\gamma}^{f,g}(x).
\]
Finally, the Clarke subdifferential formula follows from \cite[Theorem~10.31]{Rockafellar09} and $\partial_C(-\BFBE)(x)=-\partial_C\BFBE(x)$.
\end{proof}

Theorem~\ref{thm:directional} is a specialization of standard results on value-function differentiation; see \cite[Theorem~10.31]{Rockafellar09}. Related results for Moreau and Bregman--Moreau envelopes can be found in \cite[Example~10.32]{Rockafellar09} and \cite{Kan2012Moreau}, respectively. In the classical BFBE setting, the first relation in \eqref{eq:clarke-formula} was established in \cite[Proposition~4.6]{Ahookhosh21}. Here, these properties are obtained under Assumption~\ref{ass:local}, without requiring relative smoothness or the Legendre property of $h$.

For $x\in U$, let
\begin{equation}\label{eq:projection}
P_x:=P_{\range\Qmap(x)}=\Qmap(x)^\dagger\Qmap(x)
\end{equation}
denote the orthogonal projector onto $\range\Qmap(x)$. Since $\Qmap(x)$ is symmetric, we have $\ker P_x=\ker\Qmap(x)$ and $\Qmap(x)P_x=\Qmap(x)$. We write $P_x\Tmap(x):=\{P_xz:z\in\Tmap(x)\}$ for the set of projected forward--backward solutions.

The following theorem characterizes differentiability of the BFBE in terms of its active gradients and projected forward--backward solutions.
\begin{theorem}[Differentiability and projected uniqueness]\label{thm:pointwise-diff}
Suppose Assumption~\ref{ass:local} holds and let $x\in U$. The following statements are equivalent:
\begin{enumerate}[label=(\textbf{\alph*}), font=\normalfont\bfseries, leftmargin=0.7cm]
\item\label{thm:pointwise-diff:a} $\BFBE$ is Fr\'echet differentiable at $x$;
\item\label{thm:pointwise-diff:b} $\BFBE$ is strictly differentiable at $x$;
\item\label{thm:pointwise-diff:c} $\BFBE$ is Clarke regular at $x$;
\item\label{thm:pointwise-diff:d} $\widehat\partial\BFBE(x)\neq\emptyset$;
\item\label{thm:pointwise-diff:e} $\mathcal A_{h/\gamma}^{f,g}(x)$ is a singleton;
\item\label{thm:pointwise-diff:f} the differences between forward--backward solutions belong to $\ker\Qmap(x)$, that is,
\begin{equation}\label{eq:kernel-characterization}
\Tmap(x)-\Tmap(x)\subseteq\ker\Qmap(x).
\end{equation}
\item\label{thm:pointwise-diff:g} $P_x\Tmap(x)$ is a singleton.
\end{enumerate}
If these statements hold and $\Pi_\gamma(x)$ denotes the unique element of $P_x\Tmap(x)$, then
\begin{equation}\label{eq:gradient-general}
\nabla\BFBE(x)=\Qmap(x)(x-z)=\Qmap(x)(x-\Pi_\gamma(x)),\quad\forall z\in\Tmap(x),
\end{equation}
and
\begin{equation}\label{eq:projected-inverse-identity}
\Pi_\gamma(x)=P_xx-\Qmap(x)^\dagger\nabla\BFBE(x).
\end{equation}
Moreover, for every open set $W\subseteq U$, $\BFBE\in\mathcal C^1(W)$ if and only if $\BFBE$ is differentiable at every point of $W$, or equivalently, $P_x\Tmap(x)$ is a singleton for every $x\in W$.
\end{theorem}
\begin{proof}
By definition, $\mathcal A_{h/\gamma}^{f,g}(x)$ is a singleton if and only if
\[
\Qmap(x)(x-z_1)=\Qmap(x)(x-z_2),\quad\forall z_1,z_2\in\Tmap(x).
\]
This is equivalent to $z_1-z_2\in\ker\Qmap(x)$ for every $z_1,z_2\in\Tmap(x)$. Hence \ref{thm:pointwise-diff:e} and \ref{thm:pointwise-diff:f} are equivalent. Since $\ker\Qmap(x)=\ker P_x$, \ref{thm:pointwise-diff:f} holds if and only if $P_xz_1=P_xz_2$ for every $z_1,z_2\in\Tmap(x)$, which establishes the equivalence with \ref{thm:pointwise-diff:g}. If \ref{thm:pointwise-diff:e} holds, then $\partial_C\BFBE(x)=\mathcal A_{h/\gamma}^{f,g}(x)$ is a singleton by \eqref{eq:clarke-formula}. By the singleton criterion for strict differentiability \cite[Theorem~9.18]{Rockafellar09}, \ref{thm:pointwise-diff:b} holds. Clearly, \ref{thm:pointwise-diff:b} implies \ref{thm:pointwise-diff:a}, which in turn implies \ref{thm:pointwise-diff:d}.
If $v\in\widehat\partial\BFBE(x)$, then \eqref{eq:directional-formula} gives
\[
\inner{v}{d}\leq(\BFBE)'(x;d)=\min_{\zeta\in\mathcal A_{h/\gamma}^{f,g}(x)}\inner{\zeta}{d},
\quad\forall d\in\R^n.
\]
Thus $\inner{v-\zeta}{d}\leq0$ for every $d\in\R^n$ and $\zeta\in\mathcal A_{h/\gamma}^{f,g}(x)$. Taking $d=v-\zeta$ gives $v=\zeta$, which proves \ref{thm:pointwise-diff:e}.
By \eqref{eq:directional-formula} and \eqref{eq:clarke-formula}, $\BFBE$ is Clarke regular at $x$ if and only if
\[
\min_{\zeta\in\mathcal A_{h/\gamma}^{f,g}(x)}\inner{\zeta}{d}
=\max_{\zeta\in\mathcal A_{h/\gamma}^{f,g}(x)}\inner{\zeta}{d},
\quad\forall d\in\R^n.
\]
This holds if and only if $\mathcal A_{h/\gamma}^{f,g}(x)$ is a singleton, establishing the equivalence between \ref{thm:pointwise-diff:c} and \ref{thm:pointwise-diff:e}.

Suppose now that these equivalent conditions hold. By \eqref{eq:directional-formula}, we have $\nabla\BFBE(x)=\Qmap(x)(x-z)$ for every $z\in\Tmap(x)$. Since $\Pi_\gamma(x)=P_xz$ and $\Qmap(x)P_x=\Qmap(x)$, we obtain \eqref{eq:gradient-general}. Multiplying this identity by $\Qmap(x)^\dagger$ and using \eqref{eq:projection} and $P_x\Pi_\gamma(x)=\Pi_\gamma(x)$ yields \eqref{eq:projected-inverse-identity}.

Finally, by \cite[Theorem~10.31]{Rockafellar09} applied to $-\BFBE$, the gradient of $\BFBE$ is continuous relative to its set of differentiability points. Hence differentiability throughout an open set $W\subseteq U$ implies $\BFBE\in\mathcal C^1(W)$. The converse is immediate, and the equivalence with projected uniqueness follows from \ref{thm:pointwise-diff:g}.
\end{proof}

Thus, differentiability of the BFBE does not require uniqueness of the forward--backward solution. It requires only that the differences between solutions belong to $\ker\Qmap(x)$, or equivalently, that all solutions have the same orthogonal projection onto $\range\Qmap(x)$.

Theorem~\ref{thm:pointwise-diff} yields particularly simple differentiability characterizations when $\Qmap(x)$ is nonsingular or zero, as well as an almost-everywhere projected uniqueness result.
\begin{corollary}[Consequences of projected uniqueness]\label{cor:projected}
Suppose Assumption~\ref{ass:local} holds. Then:
\begin{enumerate}[label=(\textbf{\alph*}),font=\normalfont\bfseries,leftmargin=0.7cm]
\item\label{cor:projected:c} If $\det\Qmap(x)\neq0$ at $x\in U$, then $\BFBE$ is differentiable at $x$ if and only if $\Tmap(x)$ is a singleton. 

\item\label{cor:projected:d} If $\Qmap(x)=0$ at $x\in U$, then $\BFBE$ is differentiable at $x$ with $\nabla\BFBE(x)=0$.
\item\label{cor:projected:e} $P_x\Tmap(x)$ is a singleton for almost every $x\in U$. If, in addition, $\det\Qmap(x)\neq0$ for almost every $x\in U$, then $\Tmap(x)$ is a singleton for almost every $x\in U$.
\end{enumerate}
\end{corollary}
\begin{proof}
\ref{cor:projected:c} If $\det\Qmap(x)\neq0$, then $\range\Qmap(x)=\R^n$, and hence $P_x=I$. Thus $P_x\Tmap(x)=\Tmap(x)$, and the claim follows from Theorem~\ref{thm:pointwise-diff}.
\\ 
\ref{cor:projected:d} If $\Qmap(x)=0$, then $P_x=0$ and $P_x\Tmap(x)=\{0\}$. Theorem~\ref{thm:pointwise-diff} therefore gives differentiability at $x$ with $\nabla\BFBE(x)=0$.
\\
\ref{cor:projected:e} By Theorem~\ref{thm:directional}, $\BFBE$ is locally Lipschitz continuous on $U$ and hence differentiable almost everywhere by Rademacher's theorem. By Theorem~\ref{thm:pointwise-diff}, $P_x\Tmap(x)$ is a singleton for almost every $x\in U$. If $\det\Qmap(x)\neq0$ almost everywhere on $U$, Assertion~\ref{cor:projected:c} gives single-valuedness of $\Tmap$ almost everywhere on $U$.
\end{proof}

Table~\ref{tab:curvature-differentiability} summarizes Theorem~\ref{thm:pointwise-diff} and Corollary~\ref{cor:projected} according to the rank of $\Qmap(x)$.

\begin{table}[htbp]
\centering
\caption{Differentiability of the BFBE under Assumption~\ref{ass:local}, where $r=\rank\Qmap(x)$.}
\label{tab:curvature-differentiability}
\renewcommand{\arraystretch}{1.3}
\begin{tabular}{@{}lcl@{}}
\toprule
Curvature & Rank & Differentiability criterion \\
\midrule
Nonsingular & $r=n$ & Uniqueness of the forward--backward solution \\
Nonzero singular & $0<r<n$ & Uniqueness of the projected solution \\
Zero & $r=0$ & Automatic, with zero gradient \\
\bottomrule
\end{tabular}
\end{table}

The next example shows that the same singular curvature matrix can lead to different differentiability properties of the BFBE.

\begin{example}[Same curvature, different differentiability]\label{ex:projected-uniqueness}
Let $n=2$, $\gamma=1$, and consider $h(x)=\frac12(x_1^2+x_2^2)$ and $f(x)=\frac12x_2^2$.
Then, for every $x\in\R^2$,
\[
\Qmap(x)=P_x=\begin{pmatrix}1&0\\0&0\end{pmatrix},\quad
M_\gamma(z;x)=g(z)+\frac12(z_1-x_1)^2+\frac12z_2^2.
\]
We consider two choices of $g$, both satisfying Assumption~\ref{ass:local} with $U=\R^2$.

\smallskip
\noindent\textbf{Case (i).} Let $g=\delta_{\{(1,-1),(1,1)\}}$. Then $\Tmap(x)=\{(1,-1),(1,1)\}$ and $P_x\Tmap(x)=\{(1,0)\}$ for every $x\in\R^2$. The forward--backward mapping is two-valued everywhere, but $\BFBE(x)=\frac12(x_1-1)^2+\frac12$ is smooth.

\smallskip
\noindent\textbf{Case (ii): }
Let $g=\delta_{\{(-1,1),(1,1)\}}$. Then
\[
\Tmap(x)=
\begin{cases}
\{(-1,1)\},&x_1<0,\\
\{(-1,1),(1,1)\},&x_1=0,\\
\{(1,1)\},&x_1>0.
\end{cases}
\]
For every $x$ with $x_1=0$, we have $P_x\Tmap(x)=\{(-1,0),(1,0)\}$. By Theorem~\ref{thm:pointwise-diff}, the BFBE is nondifferentiable exactly on $\{x\in\R^2:x_1=0\}$. Indeed, $\BFBE(x)=\frac12(|x_1|-1)^2+\frac12$.
While smoothness of $\BFBE(\cdot)$ is clear in Case~(i), we illustrate Case~(ii) in Figure~\ref{fig:projected-uniqueness-comparison} to further emphasize on its nonsmoothness in the origin.

\begin{figure}[htbp!]
\centering
\begin{subfigure}[t]{0.48\textwidth}
\centering
\includegraphics[width=\linewidth]{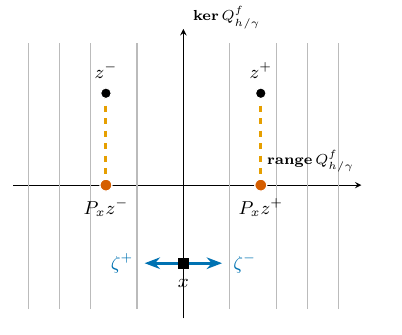}
\caption{Projection onto $\range\Qmap$}
\label{fig:pn-projection}
\end{subfigure}\hfill
\begin{subfigure}[t]{0.48\textwidth}
\centering
\includegraphics[width=\linewidth]{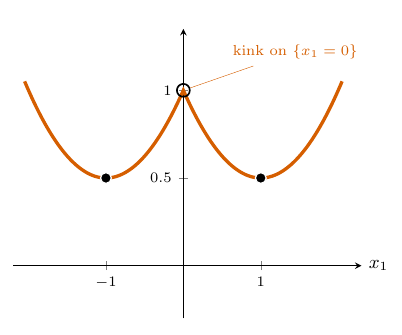}
\caption{The envelope as a function of $x_1$}
\label{fig:pn-envelope}
\end{subfigure}
\caption{Case~(ii) of Example~\ref{ex:projected-uniqueness} at a point $x$ with $x_1=0$. The two forward--backward solutions $z^{\pm}$ project onto different points of $\range\Qmap$, so the active gradients $\zeta^{\pm}=\Qmap(x)(x-z^{\pm})$ point in opposite directions and $\BFBE$ is not differentiable at $x$. In (a), the grey vertical lines are level sets of $\BFBE$; in (b), the black dots are the minimizers.}
\label{fig:projected-uniqueness-comparison}
\end{figure}

\end{example}

\subsection{{\bf Conjugate representation}}\label{subsec:restricted-conjugate}

The conjugate representation \eqref{eq:conjugate-representation} provides another way to study the differentiability of the BFBE. The following proposition establishes an exact relationship between the Clarke subdifferential of the BFBE and the subdifferential of the convex conjugate $\psi_\gamma^*$, without requiring any rank condition on $\Qmap$.

\begin{proposition}[Conjugate form of the Clarke subdifferential]\label{prop:dual-factor}
Suppose Assumption~\ref{ass:local} holds. Then, for every $x\in U$,
\begin{align}
\partial_C\BFBE(x)&=\Qmap(x)\bigl(x-\partial\psi_\gamma^*(a_\gamma(x))\bigr),\label{eq:clarke-conjugate}\\
P_x\partial\psi_\gamma^*(a_\gamma(x))&=\conv{P_x\Tmap(x)}.\label{eq:projected-conjugate}
\end{align}
Consequently, $\BFBE$ is differentiable at $x$ if and only if $P_x\partial\psi_\gamma^*(a_\gamma(x))$ is a singleton. In this case, $\Pi_\gamma(x)=P_xw$ for every $w\in\partial\psi_\gamma^*(a_\gamma(x))$.
\end{proposition}
\begin{proof}
Let $z\in\Tmap(x)$. By \eqref{eq:argmax-representation}, $\psi_\gamma(z)+\psi_\gamma^*(a_\gamma(x))=\inner{a_\gamma(x)}{z}$, and therefore $z\in\partial\psi_\gamma^*(a_\gamma(x))$. Since this set is convex, \eqref{eq:clarke-formula} gives
\[
\partial_C\BFBE(x)=\Qmap(x)\bigl(x-\conv{\Tmap(x)}\bigr)\subseteq\Qmap(x)\bigl(x-\partial\psi_\gamma^*(a_\gamma(x))\bigr).
\]
Conversely, let $w\in\partial\psi_\gamma^*(a_\gamma(x))$ and $d\in\R^n$. By \eqref{eq:conjugate-representation} and the subgradient inequality, for all small $t>0$,
\[
\BFBE(x+td)-\BFBE(x)\le c_\gamma(x+td)-c_\gamma(x)-\inner{w}{a_\gamma(x+td)-a_\gamma(x)}.
\]
Dividing by $t$, letting $t\downarrow0$, and using \eqref{eq:Da} and \eqref{eq:directional-formula}, we obtain
\[
\min_{\zeta\in\mathcal A_{h/\gamma}^{f,g}(x)}\inner\zeta d\le\inner{\Qmap(x)(x-w)}{d},\quad\forall d\in\R^n.
\]
Hence $\Qmap(x)(x-w)\in\conv{\mathcal A_{h/\gamma}^{f,g}(x)}=\partial_C\BFBE(x)$ by separation. This proves the first identity in \eqref{eq:clarke-conjugate}. Thus $\Qmap(x)\,\partial\psi_\gamma^*(a_\gamma(x))=\Qmap(x)\conv{\Tmap(x)}$, and multiplying by $\Qmap(x)^\dagger$ gives the second. The last claim follows from Theorem~\ref{thm:pointwise-diff}.
\end{proof}

\begin{remark}[Role of the projection]\label{rem:conjugate-projection}
If $\Qmap(x)$ is nonsingular, then \eqref{eq:clarke-conjugate} reads $\conv{\Tmap(x)}=\partial\psi_\gamma^*(a_\gamma(x))$; see \cite[Lemma~3.1]{ChenWangPlaniden2020} for the Moreau envelope and \cite[Proposition~2.12]{WangBauschke2021} for the Bregman--Moreau envelope. If $\Qmap(x)$ is singular, this identity may fail, and only its projection onto $\range\Qmap(x)$ survives. For example, let $n=1$, $\gamma=1$, $f=h=\frac12|\cdot|^2$, and $g(z)=\sqrt{|z|}-\frac12z^2$. Then $\Qmap\equiv0$, $\psi_\gamma=\sqrt{|\cdot|}$, and $\Tmap(x)=\{0\}$, whereas $\psi_\gamma^*=\delta_{\{0\}}$ and $\partial\psi_\gamma^*(a_\gamma(x))=\partial\psi_\gamma^*(0)=\R$.
\end{remark}

In Case (i) of Example~\ref{ex:projected-uniqueness}, $\psi_\gamma^*(y)=y_1+|y_2|-1$ and $a_\gamma(x)=(x_1,0)$. Although the full conjugate is nondifferentiable at every point of $a_\gamma(U)=\R\times\{0\}$, its restriction to this line is smooth. In Case (ii), $\psi_\gamma^*(y)=|y_1|+y_2-1$, and its restriction is nondifferentiable at the origin. The next theorem explains this relationship under a constant-rank assumption on $\Qmap$.

For a local $\mathcal C^1$ parameterization $\eta:V\to\mathcal D$, where $V\subseteq\R^r$ is open and $\eta$ has a $\mathcal C^1$ inverse on its image, differentiability of a function $F:\mathcal D\to\R$ at $a=\eta(u)$ means differentiability of $F\circ\eta$ at $u$. The tangent space to $\mathcal D$ at $a$ is $\range D\eta(u)$. If $F$ is differentiable at $a$, its derivative is given by $DF(a)[D\eta(u)[w]]:=D(F\circ\eta)(u)[w]$ for every $w\in\R^r$.

\begin{theorem}[Restricted conjugate]\label{thm:tangential-conjugate}
Suppose Assumption~\ref{ass:local} holds and $\Qmap$ has constant rank $r$ near $\ov x\in U$. Then $\ov x$ has an open neighborhood $U_0\subseteq U$ such that $\mathcal D_\gamma:=a_\gamma(U_0)$ is an $r$-dimensional embedded $\mathcal C^1$ manifold whose tangent space at $a_\gamma(x)$ is $\range\Qmap(x)$ for every $x\in U_0$. Moreover, the restricted conjugate $F_\gamma:=\psi_\gamma^*|_{\mathcal D_\gamma}$ is finite-valued and, for every $x\in U_0$, it is differentiable at $a_\gamma(x)$ if and only if $\BFBE$ is differentiable at $x$. In this case,
\begin{equation}\label{eq:intrinsic-gradient-conjugate}
\nabla_{\mathcal D_\gamma}F_\gamma(a_\gamma(x))=\Pi_\gamma(x),
\end{equation}
where $\nabla_{\mathcal D_\gamma}F_\gamma(a_\gamma(x))$ denotes the unique vector $u\in\range\Qmap(x)$ satisfying $DF_\gamma(a_\gamma(x))[v]=\inner{u}{v}$ for every $v\in\range\Qmap(x)$.
\end{theorem}
\begin{proof}
Since $Da_\gamma=\Qmap$, the constant-rank theorem \cite[Theorem~9.32]{Rudin1976} provides an open neighborhood $U_0\subseteq U$ of $\ov x$ for which $\mathcal D_\gamma$ is a manifold as claimed. By \eqref{eq:conjugate-representation}, $\BFBE=c_\gamma-F_\gamma\circ a_\gamma$ on $U_0$. Since $\BFBE$ and $c_\gamma$ are finite on $U$, $F_\gamma$ is finite-valued on $\mathcal D_\gamma$.
Fix $x\in U_0$. The same theorem provides a $\mathcal C^1$ mapping $s$ from a neighborhood of $a_\gamma(x)$ in $\mathcal D_\gamma$ into $U_0$ such that $a_\gamma\circ s=\id$ and $s(a_\gamma(x))=x$. Composing the above identity with $s$ gives $F_\gamma=(c_\gamma-\BFBE)\circ s$ near $a_\gamma(x)$. Since $c_\gamma$, $a_\gamma$, and $s$ are continuously differentiable, these two identities prove the equivalence.
Suppose now that $\BFBE$ is differentiable at $x$. Let $v\in\range\Qmap(x)$ and set $d:=Ds(a_\gamma(x))[v]$. Differentiating $a_\gamma\circ s=\id$ gives $\Qmap(x)d=v$. By the chain rule, \eqref{eq:Da}, \eqref{eq:gradient-general}, and the symmetry of $\Qmap(x)$,
\[
\begin{aligned}
DF_\gamma(a_\gamma(x))[v]
&=\inner{\Qmap(x)x}{d}-\inner{\Qmap(x)(x-\Pi_\gamma(x))}{d}\\
&=\inner{\Pi_\gamma(x)}{\Qmap(x)d}=\inner{\Pi_\gamma(x)}{v}.
\end{aligned}
\]
Since $\Pi_\gamma(x)\in\range\Qmap(x)$, this proves \eqref{eq:intrinsic-gradient-conjugate}.
\end{proof}

Theorem~\ref{thm:tangential-conjugate} shows that, under constant rank, differentiability of the BFBE is equivalent to differentiability of the conjugate along the local dual image. Its gradient along this image is precisely the projected forward--backward solution.
\subsection{{\bf Regularity of the BFBE and the projected mapping}}
We now relate the regularity of the BFBE to that of the projected mapping $\Pi_\gamma$ by means of \eqref{eq:gradient-general} and \eqref{eq:projected-inverse-identity}. Under the constant-rank assumption, the Moore--Penrose inverse and the orthogonal projector inherit the regularity of $\Qmap$.

\begin{theorem}[Projected regularity]\label{thm:projected-regularity}
Suppose Assumption~\ref{ass:local} holds and let $W\subseteq U$ be open. Assume that $\Qmap$ has constant rank on $W$ and that $\BFBE$ is differentiable on $W$. Then $\Pi_\gamma$ is well defined and continuous on $W$. Moreover, the following assertions hold:
\begin{enumerate}[label=(\textbf{\alph*}),font=\normalfont\bfseries,leftmargin=0.7cm]
\item\label{thm:projected-regularity:a} If $\Qmap\in\mathcal C_{\mathrm{loc}}^{0,\alpha}(W)$ for some $\alpha\in(0,1]$, then $\BFBE\in\mathcal C_{\mathrm{loc}}^{1,\alpha}(W)$ if and only if $\Pi_\gamma\in\mathcal C_{\mathrm{loc}}^{0,\alpha}(W)$.

\item\label{thm:projected-regularity:b} If $\Qmap\in\mathcal C^1(W)$, then $\BFBE\in\mathcal C^2(W)$  if and only if 
$\Pi_\gamma\in\mathcal C^1(W)$.
In this case, for every $x\in W$ and $d\in\R^n$,
\begin{equation}\label{eq:hessian-projected}
\nabla^2\BFBE(x)d=D\Qmap(x)[d]\bigl(x-\Pi_\gamma(x)\bigr)+\Qmap(x)\bigl(d-D\Pi_\gamma(x)[d]\bigr).
\end{equation}
\end{enumerate}
\end{theorem}
\begin{proof}
By Theorem~\ref{thm:pointwise-diff}, $\Pi_\gamma$ is well defined on $W$ and $\BFBE\in\mathcal C^1(W)$. Since $\Qmap$ is continuous and has constant rank on $W$, both $x\mapsto\Qmap(x)^\dagger$ and $x\mapsto P_x=\Qmap(x)^\dagger\Qmap(x)$ are continuous. Hence \eqref{eq:projected-inverse-identity} implies that $\Pi_\gamma$ is continuous on $W$.

Suppose $\Qmap\in\mathcal C_{\mathrm{loc}}^{0,\alpha}(W)$. Since the Moore--Penrose inverse is locally Lipschitz on the set of matrices of fixed rank, both $x\mapsto\Qmap(x)^\dagger$ and $x\mapsto P_x$ belong to $\mathcal C_{\mathrm{loc}}^{0,\alpha}(W)$. If $\Pi_\gamma\in\mathcal C_{\mathrm{loc}}^{0,\alpha}(W)$, then \eqref{eq:gradient-general} implies that $\BFBE\in\mathcal C_{\mathrm{loc}}^{1,\alpha}(W)$. Conversely, if $\BFBE\in\mathcal C_{\mathrm{loc}}^{1,\alpha}(W)$, then \eqref{eq:projected-inverse-identity} implies that $\Pi_\gamma\in\mathcal C_{\mathrm{loc}}^{0,\alpha}(W)$. This proves Assertion~\ref{thm:projected-regularity:a}.
If $\Qmap\in\mathcal C^1(W)$, then $x\mapsto\Qmap(x)^\dagger$ and $x\mapsto P_x$ are continuously differentiable on $W$ \cite{GolubPereyra1973}. Hence \eqref{eq:gradient-general} gives $\BFBE\in\mathcal C^2(W)$ whenever $\Pi_\gamma\in\mathcal C^1(W)$, while \eqref{eq:projected-inverse-identity} gives the converse. Finally, differentiating \eqref{eq:gradient-general} in the direction $d\in\R^n$ yields \eqref{eq:hessian-projected}.
\end{proof}

Theorem~\ref{thm:projected-regularity} does not require single-valuedness of $\Tmap$. In particular, the BFBE and its projected mapping may be smooth even when $\Tmap$ is set-valued throughout an open set, as in Case (i) of Example~\ref{ex:projected-uniqueness}. If $\Qmap$ is nonsingular on $W$, then $\Pi_\gamma=\Tmap$, and at a fixed point $x=\Tmap(x)$ formula \eqref{eq:hessian-projected} reduces to $\nabla^2\BFBE(x)=\Qmap(x)\bigl(I-D\Tmap(x)\bigr)$, which is the formula in \cite[Theorem~4.8]{Ahookhosh21}. The next example shows that the constant-rank assumption cannot be dropped.

\begin{example}[Failure of continuity under changing rank]\label{ex:variable-rank}
Let $n=1$, $\gamma=1$, and $h(x)=\frac12x^2$, $f(x)=\frac12x^2-\frac1{12}x^4$, and $g=\delta_{\{1\}}$. Then
$Q_h^f(x)=h''(x)-f''(x)=x^2$. Thus $Q_h^f(x)\geq0$, with rank one for $x\neq0$ and rank zero at $x=0$. Moreover, $f$ is $1$-smooth relative to $h$, and the effective kernel $h-f=\frac1{12}|\cdot|^4$ is strictly convex.
Since $g=\delta_{\{1\}}$, we have $T_h^{f,g}(x)=\{1\}$ for every $x\in\R$. In particular, Assumption~\ref{ass:local} holds on $\R$, since every finite sublevel set of the model is contained in $\{1\}$. A direct calculation gives
\[
\varphi_h^{f,g}(x)=\frac14x^4-\frac13x^3+\frac12.
\]
Hence the BFBE is $\mathcal C^\infty$. On the other hand,
\[
P_x=\begin{cases}1,&x\neq0,\\0,&x=0,\end{cases}
\quad\text{and}\quad
\Pi_1(x)=\begin{cases}1,&x\neq0,\\0,&x=0.\end{cases}
\]
Thus $\Pi_1$ is discontinuous at $x=0$, although the BFBE is smooth and the full forward--backward mapping is single-valued and constant.
\end{example}
\begin{remark}[Relation to the literature]\label{rem:known-regime}\label{rem:dual-interpretation}
Let $0<\gamma<1/L_f$. Under the assumptions of \cite[Theorem~4.1]{Ahookhosh21}, the BFBE is the Bregman--Moreau envelope of $\varphi$ with the Legendre kernel $\widehat h_\gamma=h/\gamma-f$, and $\nabla^2\widehat h_\gamma=\Qmap$. In this regime, the equivalence of \ref{thm:pointwise-diff:a} and \ref{thm:pointwise-diff:b} in Theorem~\ref{thm:pointwise-diff} is contained in \cite[Proposition~4.6]{Ahookhosh21}, and that of \ref{thm:pointwise-diff:a} and \ref{thm:pointwise-diff:f} also follows from the Clarke subdifferential formula in \cite[Theorem~3.1]{Kan2012Moreau}. If $\Qmap$ is positive definite on $C$, then \eqref{eq:kernel-characterization} reduces to single-valuedness of $\Tmap$; see \cite[Corollary~3.1]{Kan2012Moreau}. Theorem~\ref{thm:pointwise-diff} holds for every $\gamma>0$, and $\widehat h_\gamma$ need not be convex. The regularity results for generalized proximal mappings and conjugates in \cite[Proposition~5.9, Theorem~5.10, and Proposition~5.16]{Oikonomidis2026Regularity} concern mappings that are locally single-valued, whereas Theorem~\ref{thm:projected-regularity} allows $\Tmap$ to be set-valued.
\end{remark}

\begin{remark}[The Bregman--Moreau envelope]\label{rem:bregman-moreau}
Let $f\equiv0$ and let $h$ be a Legendre kernel. Then
\[
M_\gamma(z;x)=g(z)+\frac1\gamma D_h(z,x),\quad
\Tmap=\prox_g^{h/\gamma},\quad
\BFBE=g^{h/\gamma},
\]
that is, the forward--backward mapping and the BFBE are the Bregman proximal mapping and the Bregman--Moreau envelope of $g$ with kernel $h/\gamma$. Moreover,
\[
\Qmap(x)=\frac1\gamma\nabla^2h(x),\quad
a_\gamma(x)=\frac1\gamma\nabla h(x),\quad
\psi_\gamma=g+\frac1\gamma h,\quad
\ker\Qmap(x)=\ker\nabla^2h(x),
\]
so the curvature of the envelope is that of the kernel. The results of this section specialize as follows.
\begin{enumerate}[label=(\textbf{\alph*}),font=\normalfont\bfseries,leftmargin=0.7cm]
\item\label{rem:bregman-moreau:a} \textit{Well-posedness.} Since $f\equiv0$ is $L$-smooth relative to $h$ for every $L\ge0$, no restriction on $\gamma>0$ arises from relative smoothness. Assumption~\ref{ass:local} holds on $U$ whenever $h\in\mathcal C^2(U)$, $\dom g\cap\dom h\neq\emptyset$, $\psi_\gamma$ is lsc, and \eqref{eq:app-minorant} holds; for instance, if $g$ is bounded below and $h$ is $1$-coercive, then Lemma~\ref{lem:app-wellposed} applies with $\omega_K(z)=\inf g+\gamma^{-1}h(z)-R_K\|z\|$ and $R_K:=\max_K\|a_\gamma\|$.

\item\label{rem:bregman-moreau:b} \textit{First-order behavior.} By Theorem~\ref{thm:directional}, $g^{h/\gamma}$ is locally Lipschitz and Hadamard directionally differentiable on $U$, with
\[
(g^{h/\gamma})'(x;d)=\frac1\gamma\min_{z\in\prox_g^{h/\gamma}(x)}\inner{\nabla^2h(x)(x-z)}{d},
\quad
\partial_C g^{h/\gamma}(x)=\frac1\gamma\nabla^2h(x)\Bigl(x-\conv{\prox_g^{h/\gamma}(x)}\Bigr),
\]
which is consistent with \cite[Theorem~3.1]{Kan2012Moreau}.

\item\label{rem:bregman-moreau:c} \textit{Differentiability.} By Theorem~\ref{thm:pointwise-diff}, $g^{h/\gamma}$ is differentiable at $x\in U$ if and only if
\[
\prox_g^{h/\gamma}(x)-\prox_g^{h/\gamma}(x)\subseteq\ker\nabla^2h(x),
\]
and then $\nabla g^{h/\gamma}(x)=\gamma^{-1}\nabla^2h(x)(x-z)$ for every $z\in\prox_g^{h/\gamma}(x)$. Hence, by Corollary~\ref{cor:projected}, differentiability is equivalent to single-valuedness of $\prox_g^{h/\gamma}(x)$ if $\nabla^2h(x)\succ0$, and it holds with $\nabla g^{h/\gamma}(x)=0$ if $\nabla^2h(x)=0$, whatever $\prox_g^{h/\gamma}(x)$ is. The first case extends \cite[Corollary~3.1]{Kan2012Moreau} from open sets to single points; the second has no counterpart under positive-definite kernel curvature.

\item\label{rem:bregman-moreau:d} \textit{The Euclidean case.} For $h=\frac12\|\cdot\|^2$, we have $\Qmap=\gamma^{-1}I$, $\prox_g^{h/\gamma}=\prox_{\gamma g}$, and $g^{h/\gamma}$ is the Moreau envelope $e_\gamma g$. Part~\ref{rem:bregman-moreau:c} recovers the classical facts that $e_\gamma g$ is differentiable at $x$ if and only if $\prox_{\gamma g}(x)$ is a singleton, and that then $\nabla e_\gamma g(x)=\gamma^{-1}(x-\prox_{\gamma g}(x))$; cf.\ \cite[Example~10.32]{Rockafellar09}.

\item\label{rem:bregman-moreau:e} \textit{Conjugate geometry.} By Proposition~\ref{prop:dual-factor},
\[
\partial_C g^{h/\gamma}(x)=\frac1\gamma\nabla^2h(x)\Bigl(x-\partial\bigl(g+\gamma^{-1}h\bigr)^*\bigl(\gamma^{-1}\nabla h(x)\bigr)\Bigr).
\]
If $\nabla^2h$ has locally constant rank near $\ov x$, then the local image of $\gamma^{-1}\nabla h$ is a manifold, and, by Theorem~\ref{thm:tangential-conjugate}, $g^{h/\gamma}$ is differentiable at $x$ if and only if the restriction of $(g+\gamma^{-1}h)^*$ to this manifold is differentiable at $\gamma^{-1}\nabla h(x)$, with intrinsic gradient $\Pi_\gamma(x)$.

\item\label{rem:bregman-moreau:f} \textit{Second-order regularity.} If $h\in\mathcal C^{2,\alpha}_{\mathrm{loc}}(W)$, respectively $h\in\mathcal C^3(W)$, and $\nabla^2h$ has constant rank on an open set $W$ on which $g^{h/\gamma}$ is differentiable, then Theorem~\ref{thm:projected-regularity} shows that $g^{h/\gamma}\in\mathcal C^{1,\alpha}_{\mathrm{loc}}(W)$ if and only if $\Pi_\gamma\in\mathcal C^{0,\alpha}_{\mathrm{loc}}(W)$, respectively $g^{h/\gamma}\in\mathcal C^2(W)$ if and only if $\Pi_\gamma\in\mathcal C^1(W)$. In the latter case,
\[
\nabla^2g^{h/\gamma}(x)d=\frac1\gamma\Bigl(D^3h(x)[d]\bigl(x-\Pi_\gamma(x)\bigr)+\nabla^2h(x)\bigl(d-D\Pi_\gamma(x)[d]\bigr)\Bigr).
\]
For $h=\frac12\|\cdot\|^2$, this reduces to $\nabla^2e_\gamma g(x)=\gamma^{-1}\bigl(I-D\prox_{\gamma g}(x)\bigr)$.

\item\label{rem:bregman-moreau:g} \textit{Degenerate kernels.} Singular curvature of $g^{h/\gamma}$ comes only from $h$. For $h=\frac14\|\cdot\|^4$ and $g=\delta_{\mathbb S^{n-1}}$, the argument of Proposition~\ref{prop:quartic-singular}~\ref{prop:quartic-singular:d} gives $\prox_g^{h/\gamma}(0)=\mathbb S^{n-1}$, while part~\ref{rem:bregman-moreau:c} gives differentiability at $0$ with zero gradient. For the separable power kernels of Subsection~\ref{subsec:power}, $\ker\nabla^2h(x)=\spann\{e_i:x_i=0\}$; see Example~\ref{ex:power-binary}.

\item\label{rem:bregman-moreau:h} \textit{BELLA (see Section~\ref{sec:BELLA}).} Assumption~\ref{ass:BELLA}~\ref{ass:BELLA:a} holds with $L:=1/\gamma$ for every $\gamma>0$, and $\widehat h_\gamma=\gamma^{-1}h$ is strictly convex. If, in addition, Assumption~\ref{ass:BELLA}~\ref{ass:BELLA:b}--\ref{ass:BELLA:c} holds, then Algorithm~\ref{alg:BELLA-singular} is a linesearch on $g^{h/\gamma}$ with exact decrease $\gamma^{-1}D_h(\ov x^k,x^k)$, and Theorem~\ref{thm:BELLA-limit}~\ref{thm:BELLA-limit:d} gives $x^\star=\ov x^\star\in\prox_g^{h/\gamma}(x^\star)$ for every limit point with $x^\star\in C$.
\end{enumerate}
\end{remark}

\section{Singular curvature: examples and applications}\label{sec:classes-examples}

We now illustrate the differentiability and regularity theory of Section~\ref{sec:differentiability} through elementary examples and structured optimization problems. We first establish sufficient conditions for differentiability and a criterion for local well-posedness. We then examine three sources of singular curvature: the boundary step-size in Kullback--Leibler linear inverse problems, coordinatewise exactness in Poisson image denoising and D-optimal experimental design, and degeneracy of quartic and separable power kernels. Some technical proofs are deferred to Appendix~\ref{app:proofs}.
\subsection{{\bf Sufficient conditions and well-posedness}}\label{subsec:sufficient}

We first give sufficient conditions for differentiability of the BFBE based on strict convexity of the forward--backward model.

\begin{proposition}[Sufficient conditions for differentiability]\label{prop:strict-convex}
Suppose Assumption~\ref{ass:local} holds. If either of the following conditions holds, then $\Tmap$ is single-valued on $U$ and $\BFBE\in\mathcal C^1(U)$:
\begin{enumerate}[label=(\textbf{\alph*}),font=\normalfont\bfseries,leftmargin=0.7cm]
\item\label{prop:strict-convex:a} $\psi_\gamma$ is strictly convex;
\item\label{cor:weakly-convex} $D:=\dom g\cap\dom h$ is convex, $h$ is strictly convex on $D$, and $g+\rho h$ is convex on $D$ for some $\rho\geq0$, with $0<\gamma<\rho^{-1}$ and the convention $\rho^{-1}:=+\infty$ if $\rho=0$.
\end{enumerate}
\end{proposition}
\begin{proof}
Suppose Assertion~\ref{prop:strict-convex:a} holds. For every $x\in U$, the function $z\mapsto\psi_\gamma(z)-\inner{a_\gamma(x)}{z}$ is strictly convex and attains its minimum by Assumption~\ref{ass:local}. Hence, by \eqref{eq:argmax-representation}, $\Tmap(x)$ is a singleton. The conclusion follows from Theorem~\ref{thm:pointwise-diff}.
Suppose now that Assertion~\ref{cor:weakly-convex} holds. On $D$, we have
\[
\psi_\gamma=(g+\rho h)+\left(\frac1\gamma-\rho\right)h.
\]
Since $\gamma^{-1}-\rho>0$, $\psi_\gamma$ is strictly convex on its effective domain. Thus Assertion~\ref{prop:strict-convex:a} holds, and the conclusion follows.
\end{proof}
See also \cite{ThemelisWang2025} for relative weak convexity in Bregman proximal theory.

In particular, when $g$ is convex and $h$ is strictly convex, Proposition~\ref{prop:strict-convex} ensures single-valuedness of $\Tmap$ and continuous differentiability of the BFBE under Assumption~\ref{ass:local}. When $\rank\Qmap$ is constant on $C$ and Assumption~\ref{ass:local} holds with $U=C$, Theorem~\ref{thm:tangential-conjugate} applies near every point of $C$, and Theorem~\ref{thm:projected-regularity} applies with $W=C$ if $\BFBE$ is differentiable on $C$. To verify Assumption~\ref{ass:local} in the subsequent applications, we use the following lemma.

\begin{lemma}[Well-posedness from a uniform minorant]\label{lem:app-wellposed}
Let $U\subseteq C$ be nonempty and open. Suppose $f,h\in\mathcal C^2(U)$, $\dom g\cap\dom h\neq\emptyset$, and $\psi_\gamma$ is lsc. Assume that, for every $\ov x\in U$, there exist a neighborhood $V\subseteq U$ of $\ov x$ and a level-bounded function $\omega_V:\R^n\to\Rinf$ such that
\begin{equation}\label{eq:app-minorant}
\psi_\gamma(z)-\inner{a_\gamma(x)}{z}\geq\omega_V(z),\quad\forall z\in\R^n,\quad\forall x\in V.
\end{equation}
Then Assumption~\ref{ass:local} holds on $U$.
\end{lemma}
\begin{proof}
Fix $\ov x\in U$ and let $V$ and $\omega_V$ satisfy \eqref{eq:app-minorant}. By continuity of $c_\gamma$, there exist a neighborhood $V_0\subseteq V$ of $\ov x$ and $m\in\R$ such that $c_\gamma(x)\geq m$ for every $x\in V_0$. By \eqref{eq:model-dual-form}, we obtain
\[
M_\gamma(z;x)\geq m+\omega_V(z),\quad\forall z\in\R^n,\quad\forall x\in V_0.
\]
Consequently, for every $\alpha\in\R$,
\[
\bigcup_{x\in V_0}\{z:M_\gamma(z;x)\leq\alpha\}\subseteq\{z:\omega_V(z)\leq\alpha-m\}.
\]
Since $\omega_V$ is level-bounded, the set on the right-hand side is bounded. Hence $M_\gamma$ is level-bounded in $z$ locally uniformly in $x$, and Assumption~\ref{ass:local} holds.
\end{proof}
In subsequent applications of Lemma~\ref{lem:app-wellposed}, we verify \eqref{eq:app-minorant} on a compact neighborhood $K\subseteq U$ of $\ov x$, with a corresponding minorant $\omega_K$.
\subsection{{\bf Model examples of the rank regimes}}\label{subsec:model-examples}
The following examples illustrate the role of curvature rank in differentiability of the BFBE, even when all problem functions are smooth. In each example, $f$, $g$, and $h$ are polynomials, $\psi_\gamma$ is $1$-coercive, and $a_\gamma$ is locally bounded. Hence, by Lemma~\ref{lem:app-wellposed}, Assumption~\ref{ass:local} holds on $U=\R^n$.

\begin{example}[Zero rank]\label{ex:zero-rank}
Let $n=1$, $h(x)=\frac12x^2$, $f(x)=\frac{1}{2\gamma}x^2$, and $g(z)=(z^2-1)^2-\frac{1}{2\gamma}z^2$.
Then $\Qmap(x)=0$, and the forward--backward model reduces to
$M_\gamma(z;x)=(z^2-1)^2$.
Hence
\[
\Tmap(x)=\{-1,1\},\quad \BFBE(x)=0,\quad\forall x\in\R.
\]
Since the model is coercive and independent of $x$, Assumption~\ref{ass:local} holds on $U=\R$. Thus, the BFBE is $\mathcal C^\infty$, although $\Tmap$ is two-valued everywhere.
\end{example}

\begin{example}[Intermediate rank]\label{ex:intermediate-rank}
Let $n=2$ and $h(x)=\frac12\|x\|^2$. Choose $q,\theta>0$ such that $q<\gamma^{-1}$ and $\theta>q$, and set
\begin{equation*}
f(x)=\frac12\left[\left(\frac1\gamma-q\right)x_1^2+\frac1\gamma x_2^2\right], \quad g(z)=\frac12\left(\theta-\frac1\gamma\right)z_1^2+(z_2^2-1)^2-\frac1{2\gamma}z_2^2.
\end{equation*}
Then
\begin{equation*}
\Qmap=
\begin{pmatrix}
q&0\\
0&0
\end{pmatrix},
\end{equation*}
so $\rank\Qmap=1$ and $\ker\Qmap=\spann\{e_2\}$. The forward--backward model admits the representation
\[
M_\gamma(z;x)=\frac\theta2\left(z_1-\frac q\theta x_1\right)^2+(z_2^2-1)^2+\frac q2\left(1-\frac q\theta\right)x_1^2.
\]
Consequently,
\[
\Tmap(x)=\left\{\left(\frac q\theta x_1,-1\right),\left(\frac q\theta x_1,1\right)\right\},\quad
\BFBE(x)=\frac q2\left(1-\frac q\theta\right)x_1^2.
\]
The model is level-bounded in $z$ locally uniformly in $x$, so Assumption~\ref{ass:local} holds on $U=\R^2$. The two minimizers differ only along $\ker\Qmap$, and their common projection onto $\range\Qmap$ is
$\Pi_\gamma(x)=\left(\frac q\theta x_1,0\right)$.
Thus, both $\BFBE$ and $\Pi_\gamma$ are $\mathcal C^\infty$, although $\Tmap$ is two-valued everywhere.
Figure~\ref{fig:projected-uniqueness} illustrates the two minimizers of the forward--backward model (panel~\subref{fig:pu-model}) and their common projection onto $\range\Qmap$ (panel~\subref{fig:pu-projection}).
Moreover, $a_\gamma(x)=(qx_1,0)$, so $\mathcal D_\gamma=\R\times\{0\}$, and $\psi_\gamma(z)=\frac\theta2z_1^2+(z_2^2-1)^2$. The restricted conjugate is
\[
F_\gamma(y_1,0)=\frac{y_1^2}{2\theta},\quad
\nabla_{\mathcal D_\gamma}F_\gamma(a_\gamma(x))=\Pi_\gamma(x),
\]
in agreement with Theorem~\ref{thm:tangential-conjugate}. However, the full conjugate
\[
\psi_\gamma^*(y)=\frac{y_1^2}{2\theta}+\sup_{t\in\R}\{y_2t-(t^2-1)^2\}
\]
is nondifferentiable on $\mathcal D_\gamma$, since the second term has left and right derivatives $-1$ and $1$, respectively, at $y_2=0$. Thus, differentiability of the restricted conjugate does not imply differentiability of the full conjugate.

\begin{figure}[t]
\centering
\begin{subfigure}[t]{0.48\textwidth}
\centering
\includegraphics[width=\linewidth]{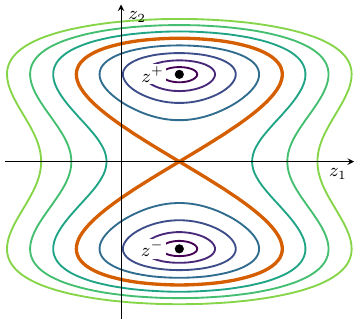}
\caption{Forward--backward model}
\label{fig:pu-model}
\end{subfigure}\hfill
\begin{subfigure}[t]{0.48\textwidth}
\centering
\includegraphics[width=\linewidth]{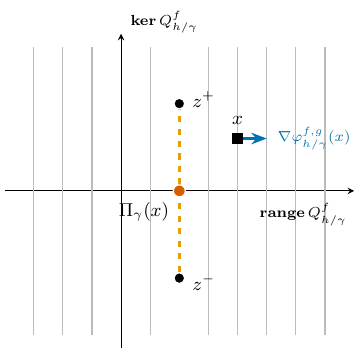}
\caption{Orthogonal projection}
\label{fig:pu-projection}
\end{subfigure}
\caption{Projected uniqueness in Example~\ref{ex:intermediate-rank}. The two minimizers of the forward--backward model have the same orthogonal projection onto $\range\Qmap$.}
\label{fig:projected-uniqueness}
\end{figure}

\end{example}

\begin{example}[Full rank]\label{ex:full-rank}
Let $n=1$, $h(x)=\frac12x^2$, $f(x)=\frac12\left(\frac1\gamma-q\right)x^2$, and
$g(z)=(z^2-1)^2-\frac1{2\gamma}z^2$,
where $0<q<\gamma^{-1}$. Then $\Qmap(x)=q>0$, and
$M_\gamma(z;x)=\frac q2x^2-qxz+(z^2-1)^2$.
The model is level-bounded in $z$ locally uniformly in $x$, so Assumption~\ref{ass:local} holds on $U=\R$. Since $\Tmap(0)=\{-1,1\}$, Theorem~\ref{thm:directional} gives
$(\BFBE)'(0;d)=\min\{-qd,qd\}=-q|d|$.
Since this directional derivative is not linear in $d$, the BFBE is not differentiable at the origin.
\end{example}

\subsection{{\bf Boundary step-size: Kullback--Leibler linear inverse problems}}\label{subsec:kl}

In linear inverse problems, one seeks to recover an unknown signal $\ov x$ from noisy measurements $b\approx A\ov x$, where $A\in\R^{m\times n}$ models the acquisition process. Such problems are typically ill-posed and require regularization \cite{EnglHankeNeubauer1996,BerteroBoccacci1998}. In emission tomography \cite{VardiSheppKaufman1985}, astronomy, and fluorescence microscopy \cite{Bertero2009Poisson}, the quantities $A$, $\ov x$, and $b$ are nonnegative, and divergences adapted to positivity are preferable to the least-squares misfit \cite{Csiszar1991,Byrne1993SMART}.

For $u,v\in\R^m_{++}$, we write $u\oslash v$ for componentwise division and $\log u$ for the componentwise logarithm, $\mathrm{Diag}(u)$ is the diagonal matrix with diagonal $u$, and $\mathbf 1$ is the all-ones vector. 

\begin{assumption}[KL data]\label{ass:kl}
The matrix $A\in\R^{m\times n}$ has nonnegative entries, no row or column of $A$ is identically zero, and $b\in\R^m_{++}$.
\end{assumption}
Let $a_i^\top$ denote the $i$-th row of $A$, and define
\begin{equation}\label{eq:kl-supports}
S_i:=\{j:a_{ij}>0\},\quad
c_j:=\sum_{i=1}^m a_{ij},\quad
L:=\max_{1\le j\le n}c_j,\quad
J^*:=\{j:c_j=L\}.
\end{equation}

With the Kullback--Leibler divergence $\mathrm{KL}(u,v):=\sum_i\bigl(u_i\log(u_i/v_i)-u_i+v_i\bigr)$ and the convention $0\log0=0$, we consider
\begin{equation}\label{eq:kl-problem}
\min_{x\in\R^n_{++}}\ f(x)+g(x),
\quad
f(x):=\mathrm{KL}(Ax,b).
\end{equation}
Its minimization underlies the simultaneous multiplicative algebraic reconstruction technique (SMART) in tomography \cite{Byrne1993SMART}. Typical regularizers are convex priors (nonnegativity, flux constraints, $\lambda\|x\|_1$, total variation) and nonconvex sparsity priors ($\lambda\|x\|_0$, cardinality constraints, log-penalties). As the kernel we use the Boltzmann--Shannon entropy
\begin{equation}\label{eq:kl-entropy}
h(x):=\sum_{j=1}^n x_j\log x_j,\quad \dom h=\R^n_+,\quad C=\R^n_{++},
\end{equation}
with $\nabla h(x)=\mathbf 1+\log x$ and $\nabla^2h(x)=\mathrm{Diag}(x)^{-1}$ on $C$.

\begin{fact}[Relative smoothness of the KL fidelity]\label{fact:kl-relsmooth}\cite[Lemma~8]{BauschkeBolteTeboulle2017}
Suppose Assumption~\ref{ass:kl} holds, and let $h$ be given by \eqref{eq:kl-entropy}. Then $f$ is convex and of class $\mathcal C^\infty(C)$, with
\begin{equation}\label{eq:kl-derivatives}
\nabla f(x)=A^\top\log(Ax\oslash b),\quad
\nabla^2f(x)=A^\top\mathrm{Diag}(Ax)^{-1}A,
\end{equation}
and, for every $x\in C$ and $d\in\R^n$,
\begin{equation}\label{eq:kl-chain}
0\le\inner{\nabla^2f(x)d}{d}=\sum_{i=1}^m\frac{\inner{a_i}{d}^2}{\inner{a_i}{x}}
\le\sum_{j=1}^n c_j\frac{d_j^2}{x_j}
\le L\inner{\nabla^2h(x)d}{d}.
\end{equation}
Consequently, $f$ is $L$-smooth relative to $h$; see also \cite[Section~6.3]{HanzelyRichtarikXiao2021}.
\end{fact}

The constant $L$ is optimal by Lemma~\ref{lem:kl-sharp} in Appendix~\ref{app:proofs}. Thus, $\gamma=1/L$ is the boundary step-size of the classical regime $0<\gamma<1/L$ in \cite{Ahookhosh21}. For $\gamma=1/L$ and $g\equiv0$, the forward--backward step is given by $z_j=x_j\prod_i\bigl(b_i/\inner{a_i}{x}\bigr)^{a_{ij}/L}$, which is SMART when $A$ is column-normalized \cite{Byrne1993SMART}.

To characterize the kernel of $\Qmap(x)$ at $\gamma=1/L$, let $\mathcal G(A)$ be the bipartite graph whose vertices are the row and column indices of $A$, with an edge between row $i$ and column $j$ whenever $a_{ij}>0$. Let $\mathcal C_1,\dots,\mathcal C_p$ be the column sets of its connected components, and let $\mathbf 1_{\mathcal C_l}$ denote the indicator vector of $\mathcal C_l$. Define
\begin{equation}\label{eq:kl-K}
\mathcal K:=\spann\{\mathbf 1_{\mathcal C_l}:\mathcal C_l\subseteq J^*\},
\quad
\kappa(A):=\dim\mathcal K.
\end{equation}

\begin{proposition}[Singular curvature of the KL model]\label{prop:kl-singular}
Suppose Assumption~\ref{ass:kl} holds, let $h$ be given by \eqref{eq:kl-entropy}, and set $\gamma=1/L$. Then, for every $x\in C$:
\begin{enumerate}[label=(\textbf{\alph*}),font=\normalfont\bfseries,leftmargin=0.7cm]
\item\label{prop:kl-singular:a} $\Qmap(x)=L\,\mathrm{Diag}(x)^{-1}-A^\top\mathrm{Diag}(Ax)^{-1}A\succeq0$;
\item\label{prop:kl-singular:b} $\ker\Qmap(x)=\mathrm{Diag}(x)\,\mathcal K$ and $\range\Qmap(x)=\mathrm{Diag}(x)^{-1}\mathcal K^\perp$, so that $\rank\Qmap(x)=n-\kappa(A)$;
\item\label{prop:kl-singular:c} $\Qmap(x)$ is singular if and only if some connected component of $\mathcal G(A)$ has all its column sums equal to $L$. In particular, if all column sums of $A$ are equal and $\mathcal G(A)$ is connected, then $\ker\Qmap(x)=\spann\{x\}$ and $\rank\Qmap(x)=n-1$.
\end{enumerate}
Hence $\Qmap\in\mathcal C^\infty(C)$ has constant rank on $C$, while its range may vary with $x$.
\end{proposition}
\begin{proof}
See Appendix~\ref{app:proofs}.
\end{proof}

\begin{remark}[Interpretation and well-posedness]\label{rem:kl-interpretation}
\begin{enumerate}[label=(\textbf{\alph*}),font=\normalfont\bfseries,leftmargin=0.7cm]
\item \label{rem:kl-interpretation:a} If $A$ is column-normalized and $\mathcal G(A)$ is connected, then $\frac{d^2}{dt^2}f(tx)|_{t=1}=\sum_i\inner{a_i}{x}=L\,\mathbf 1^\top x=\frac{d^2}{dt^2}Lh(tx)|_{t=1}$. The fidelity and the scaled kernel thus have identical curvature along the ray through $x$. By Theorem~\ref{thm:pointwise-diff}, $\BFBE$ is differentiable at $x$ if and only if any two points of $\Tmap(x)$ differ by a multiple of $x$.
\item \label{rem:kl-interpretation:b} If $g$ is proper, lsc, and bounded below on $\R^n_+$ with $\dom g\cap\R^n_+\neq\emptyset$, then Lemma~\ref{lem:app-wellposed} applies with $\omega_K(z)=\inf_{\R^n_+}g+L\,h(z)-R_K\|z\|$ and $R_K:=\max_K\|a_\gamma\|$, because the entropy grows superlinearly. Hence Assumption~\ref{ass:local} holds on $U=C$.
\item \label{rem:kl-interpretation:c} If, in addition to \ref{rem:kl-interpretation:b}, $g$ is convex, then $\psi_\gamma=g+Lh$ is strictly convex, so $\Tmap$ is single-valued and $\BFBE\in\mathcal C^1(C)$ by Proposition~\ref{prop:strict-convex}. The singular curvature then enters elsewhere. By Proposition~\ref{prop:kl-singular}~\ref{prop:kl-singular:b}, the rank of $\Qmap$ is constant on $C$, so Theorem~\ref{thm:projected-regularity} applies with $W=C$: second-order regularity of $\BFBE$ is governed only by the component $P_x\Tmap(x)$ of the forward--backward step that is visible to the envelope. 
Moreover, if $\dom g\cap C\neq\emptyset$, then $\Tmap(C)\subseteq C$, because the directional derivative of $h$ at a boundary point of $\R^n_+$ toward a point of $C$ is $-\infty$. In this case, BELLA at the boundary step-size $\gamma=1/L$ is covered by Section~\ref{sec:BELLA}. For nonconvex sparsity priors such as $\lambda\|x\|_0$, differentiability is no longer automatic, and Theorem~\ref{thm:pointwise-diff} decides it. For such priors, $\Tmap(x)$ may also contain points with zero coordinates, and then the results of Section~\ref{sec:BELLA} do not apply.
\end{enumerate}
\end{remark}

\subsection{{\bf Coordinatewise exactness}} \label{subsec:exact}

The next two applications use a separable kernel $h(x)=\sum_{i=1}^n h_i(x_i)$ for $x\in\R^n$, with $h_i:\R\to\Rinf$ and $h_i\in\mathcal C^2(C_i)$, where $C_i:=\inter{\dom{h_i}}$ and $C=C_1\times\dots\times C_n$. In both models, singular curvature arises in coordinates where the smooth term coincides with the scaled kernel up to an affine function. For a given $\gamma>0$, we call an index $i$ \textit{exact} if there exist $\alpha_i\in\R$ and a function $\widetilde f_i$ of $x_{-i}:=(x_j)_{j\neq i}$ such that
\begin{equation}\label{eq:exact-coordinate}
f(x)=\frac1\gamma h_i(x_i)+\alpha_ix_i+\widetilde f_i(x_{-i}),\quad\forall x\in C.
\end{equation}

\begin{lemma}[Exact coordinates]\label{lem:exact-coords}
Suppose $f,h\in\mathcal C^2(C)$ and $h$ is separable as above. Fix $\gamma>0$, let $I$ be a set of exact indices, and let $E_I:=\spann\{e_i:i\in I\}$. Then:
\begin{enumerate}[label=(\textbf{\alph*}),font=\normalfont\bfseries,leftmargin=0.7cm]
\item\label{lem:exact-coords:a} $E_I\subseteq\ker\Qmap(x)$ for every $x\in C$.
\item\label{lem:exact-coords:b} For $i\in I$, $a_{\gamma,i}\equiv-\alpha_i$, and $a_\gamma$, $c_\gamma$, $\Tmap$, and $\BFBE$ do not depend on $x_i$.
\item\label{lem:exact-coords:c} Suppose Assumption~\ref{ass:local} holds on $U\subseteq C$ and $g(z)=\sum_{i=1}^n g_i(z_i)$ for $z\in\R^n$, with $g_i:\R\to\Rinf$. Then $\Tmap(x)=\prod_{i=1}^nT_i(x)$ for every $x\in U$, where
\[
T_i(x):=\argmin_{t\in\R}\left\{g_i(t)+\frac1\gamma h_i(t)-a_{\gamma,i}(x)t\right\}.
\]
For $i\in I$, the set $T_i(x)$ does not depend on $x$ and equals
\[
T_i^*:=\argmin_{t\in\R}\left\{g_i(t)+\frac1\gamma h_i(t)+\alpha_it\right\}.
\]
If, moreover, $\ker\Qmap(x)=E_I$ at $x\in U$, then $\BFBE$ is differentiable at $x$ if and only if $T_i(x)$ is a singleton for every $i\notin I$.
\end{enumerate}
\end{lemma}
\begin{proof}
Fix $i\in I$. By \eqref{eq:exact-coordinate}, $\gamma^{-1}h-f$ is the sum of $-\alpha_ix_i$ and a function of $x_{-i}$. Hence its gradient $a_\gamma$ does not depend on $x_i$, $a_{\gamma,i}\equiv-\alpha_i$, and $\Qmap(x)e_i=0$ by \eqref{eq:Da}. By \eqref{eq:c}, the terms involving $x_i$ cancel, so $c_\gamma$ does not depend on $x_i$. The same holds for $\Tmap$ and $\BFBE$ by \eqref{eq:argmax-representation} and \eqref{eq:conjugate-representation}. This proves Assertions~\ref{lem:exact-coords:a} and~\ref{lem:exact-coords:b}.

For Assertion~\ref{lem:exact-coords:c}, the product representation follows from \eqref{eq:argmax-representation} and the separability of $\psi_\gamma$. Since $\Tmap(x)\neq\emptyset$ under Assumption~\ref{ass:local}, each $T_i(x)$ is nonempty. For $i\in I$, Assertion~\ref{lem:exact-coords:b} gives $T_i(x)=T_i^*$. If $\ker\Qmap(x)=E_I$, then the product representation implies that \eqref{eq:kernel-characterization} holds if and only if $T_i(x)$ is a singleton for every $i\notin I$. The conclusion follows from Theorem~\ref{thm:pointwise-diff}.
\end{proof}

\subsubsection{{\bf Poisson image denoising: the brightest pixels}}\label{subsec:poisson}

In photon-limited imaging, the observed counts $b_i\in\{0,1,2,\dots\}$ are modeled as independent Poisson variables with means $(A\ov x)_i$ \cite{VardiSheppKaufman1985,Bertero2009Poisson}. In Poisson denoising, $A$ is the identity \cite{LeChartrandAsaki2007,FigueiredoBioucasDias2010}, and the negative log-likelihood, up to a constant, is
\begin{equation}\label{eq:poisson-f}
f(x):=\sum_{i=1}^n\bigl(x_i-b_i\log x_i\bigr),\quad x\in\R^n_{++},
\end{equation}
which equals $\mathrm{KL}(b,x)$ up to a constant. Typical regularizers are total variation, $\ell_1$-penalties, and box constraints, and nonconvex ones include log-penalties and quantization constraints $\delta_{\mathcal Q^n}$ with a finite set $\mathcal Q\subset\R_{++}$ of intensity levels. 

\begin{assumption}[Poisson data]\label{ass:poisson}
The data vector satisfies $b\in\R^n_+\setminus\{0\}$.
\end{assumption}
We set
\begin{equation}\label{eq:poisson-L}
L:=\max_{1\le i\le n}b_i,\quad I^*:=\{i:b_i=L\},\quad E^*:=\spann\{e_i:i\in I^*\}.
\end{equation}
Zero counts are thus allowed, while $L>0$ and $I^*\neq\emptyset$. We use the Burg kernel
\begin{equation}\label{eq:poisson-burg}
h(x):=-\sum_{i=1}^n\log x_i,\quad \dom h=C=\R^n_{++},
\end{equation}
with $\nabla h(x)=-\mathbf 1\oslash x$ and $\nabla^2h(x)=\mathrm{Diag}(\mathbf 1\oslash x^2)$. For the general model $\mathrm{KL}(b,Ax)$, relative smoothness holds with every $L'\ge\|b\|_1$ \cite[Lemma~7]{BauschkeBolteTeboulle2017}. In the denoising case both Hessians are diagonal, and the constant improves to $L=\max_ib_i$.

Since
\[
\nabla f(x)=\mathbf 1-b\oslash x,\quad \nabla^2f(x)=\mathrm{Diag}(b\oslash x^2),
\]
the function $f$ is convex and of class $\mathcal C^\infty$ on $C$. Moreover,
\[
\nabla^2(L'h-f)(x)=\mathrm{Diag}\bigl((L'\mathbf 1-b)\oslash x^2\bigr),
\]
so $L'h-f$ is convex on $C$ if and only if $L'\ge L$. Thus, $L$ is the smallest relative smoothness constant. At the boundary step-size $\gamma=1/L$, the kernel of the curvature matrix is spanned by the standard basis vectors corresponding to the largest observed counts.
\begin{proposition}[Singular curvature in Poisson denoising]\label{prop:poisson-singular}
Suppose Assumption~\ref{ass:poisson} holds, let $h$ be given by \eqref{eq:poisson-burg}, and set $\gamma=1/L$. Then:
\begin{enumerate}[label=(\textbf{\alph*}),font=\normalfont\bfseries,leftmargin=0.7cm]
\item\label{prop:poisson-singular:a} $\Qmap(x)=\mathrm{Diag}\bigl((L\mathbf 1-b)\oslash x^2\bigr)\succeq0$, $\ker\Qmap(x)=E^*$, and $\range\Qmap(x)=(E^*)^\perp$ for every $x\in C$. Thus $\Qmap(x)$ is singular everywhere, its rank $n-|I^*|$ is constant, and $P_x=P_{(E^*)^\perp}$ does not depend on $x$;
\item\label{prop:poisson-singular:b} the dual map $a_\gamma(x)=-\mathbf 1-(L\mathbf 1-b)\oslash x$ maps $C$ onto the relatively open subset 
\[
\mathcal D_\gamma=\{y:\ y_i=-1\ (i\in I^*),\ y_i<-1\ (i\notin I^*)\},
\]
of the affine subspace $-\mathbf 1+(E^*)^\perp$;
\item\label{prop:poisson-singular:c} every $i\in I^*$ is an exact index with $\alpha_i=1$. Hence $a_\gamma$, $c_\gamma$, $\Tmap$, and $\BFBE$ do not depend on the coordinates $x_i$ with $i\in I^*$;
\item\label{prop:poisson-singular:d} if $g$ is proper, lsc, and bounded below on $\R^n_{++}$ with $\dom g\cap\R^n_{++}\neq\emptyset$, then Assumption~\ref{ass:local} holds on $U=C$.
\end{enumerate}
\end{proposition}
\begin{proof}
Assertion~\ref{prop:poisson-singular:a} follows from \eqref{eq:Q}, since the diagonal entries $(L-b_i)/x_i^2$ vanish exactly for $i\in I^*$. For Assertion~\ref{prop:poisson-singular:b}, the formula follows from \eqref{eq:a-psi-c}, and for $i\notin I^*$ the map $x_i\mapsto-1-(L-b_i)/x_i$ is a bijection from $(0,\infty)$ onto $(-\infty,-1)$. Assertion~\ref{prop:poisson-singular:c} follows from Lemma~\ref{lem:exact-coords}~\ref{lem:exact-coords:b}, since $x_i-b_i\log x_i=Lh_i(x_i)+x_i$ for $i\in I^*$, where $h_i(t)=-\log t$.
For Assertion~\ref{prop:poisson-singular:d}, $\psi_\gamma=g+Lh$ is lsc. Define
\[
\omega(z):=\inf_C g+\sum_{i=1}^n(z_i-L\log z_i),\quad z\in C,
\]
and $\omega(z):=+\infty$ otherwise. Since $t-L\log t\to+\infty$ as $t\downarrow0$ and as $t\to+\infty$, $\omega$ is level-bounded. Moreover, $-a_{\gamma,i}(x)\ge1$ for every $i$ and every $x\in C$, and $\psi_\gamma=+\infty$ outside $C$. Hence
\[
\psi_\gamma(z)-\inner{a_\gamma(x)}{z}\ge\omega(z),\quad\forall z\in\R^n,\quad\forall x\in C,
\]
and Lemma~\ref{lem:app-wellposed} applies with $\omega_V=\omega$ for every $V$.
\end{proof}

\begin{remark}[Interpretation]\label{rem:poisson-interpretation}
\begin{enumerate}[label=(\textbf{\alph*}),font=\normalfont\bfseries,leftmargin=0.7cm]
\item In the brightest pixels $i\in I^*$, the forward--backward model is exact and independent of the base point, so the BFBE is blind to these coordinates.
\item\label{rem:poisson-interpretation:b} Under the assumptions of Assertion~\ref{prop:poisson-singular:d}, suppose additionally that $g(x)=\sum_i g_i(x_i)$, with each $g_i$ lsc and bounded below on $(0,\infty)$. Then for $i\in I^*$ the set
\[
T_i^*=\argmin_{t>0}\bigl\{g_i(t)+t-L\log t\bigr\}
\]
is a nonempty and compact subset of $(0,\infty)$ that does not depend on $x$, because $t-L\log t\to+\infty$ as $t\downarrow0$ and as $t\to\infty$. By Lemma~\ref{lem:exact-coords}~\ref{lem:exact-coords:c}, $\BFBE$ is differentiable at $x$ if and only if $T_i(x)$ is a singleton for every $i\notin I^*$. For instance, the quantization constraint $g_i=\delta_{\{q_1,q_2\}}$ gives $T_i^*=\{q_1,q_2\}$ whenever $q_2-q_1=L\log(q_2/q_1)$. Such pairs exist for every $L>0$: since $t\mapsto t-L\log t$ is strictly decreasing on $(0,L)$, strictly increasing on $(L,\infty)$, and tends to $+\infty$ at both ends, each $q_1\in(0,L)$ has exactly one partner $q_2>L$. Then $\Tmap$ is set-valued everywhere, but nonuniqueness in these exact coordinates does not prevent differentiability of the BFBE.
\item The range of $\Qmap(x)$ does not depend on $x$. Whenever $\BFBE$ is differentiable at $x$, the projected solution $\Pi_\gamma(x)$ is obtained from any forward--backward solution by setting the components in $I^*$ to zero.
\end{enumerate}
\end{remark}

\subsubsection{{\bf D-optimal experimental design: essential points}}\label{subsec:doptimal}

Let $a_1,\dots,a_n\in\R^m$ be candidate regressors and $A:=[a_1,\dots,a_n]$. A design $x\in\Delta:=\{x\in\R^n_+:\mathbf 1^\top x=1\}$ assigns weight $x_i$ to the design point $a_i$, and its information matrix is $M(x):=A\,\mathrm{Diag}(x)A^\top$. A D-optimal design maximizes $\log\det M(x)$ \cite{Pukelsheim2006,KieferWolfowitz1960}; its dual is the minimum-volume enclosing ellipsoid problem \cite{Todd2016}. In composite form, we consider
\begin{equation}\label{eq:dopt-problem}
\min_{x\in\R^n_+}\ f(x)+g(x),
\qquad f(x):=-\log\det M(x),
\end{equation}
where $f(x):=+\infty$ whenever $M(x)$ is not positive definite. The classical D-optimal design problem corresponds to $g=\delta_\Delta$. Other choices of $g$ include box constraints and restrictions to discrete design weights.

\begin{assumption}[Design data]\label{ass:dopt}
The matrix $A\in\R^{m\times n}$ has rank $m$, and $a_i\neq0$ for every $i$.
\end{assumption}

We use the Burg kernel \eqref{eq:poisson-burg} with $C=\R^n_{++}$. For every $x\in C$, define the orthogonal projector
\begin{equation}\label{eq:dopt-G}
G(x):=\mathrm{Diag}(x)^{1/2}A^\top M(x)^{-1}A\,\mathrm{Diag}(x)^{1/2}.
\end{equation}
Its diagonal entries $\ell_i(x):=x_i a_i^\top M(x)^{-1}a_i$ are called leverage scores. A design point $a_i$ is called \textit{essential} if $a_i\notin\spann\{a_j:j\neq i\}$. We write $I_e$ for the set of essential indices and $E_e:=\spann\{e_i:i\in I_e\}$.

\begin{fact}[Relative smoothness of the D-optimal objective]\label{fact:dopt-relsmooth}\cite[Proposition~2.2]{LuFreundNesterov2018}
Suppose Assumption~\ref{ass:dopt} holds, and let $h$ be given by \eqref{eq:poisson-burg}. Then $f\in\mathcal C^\infty(C)$ is convex,
\begin{equation}\label{eq:dopt-derivatives}
\nabla f(x)=-\bigl(a_i^\top M(x)^{-1}a_i\bigr)_{i=1}^n,
\quad
\nabla^2f(x)=\bigl(A^\top M(x)^{-1}A\bigr)\circ\bigl(A^\top M(x)^{-1}A\bigr),
\end{equation}
where $\circ$ is the Hadamard product, and $h\pm f$ are convex on $C$. That is, $f$ is $1$-smooth relative to $h$.
\end{fact}

The constant $1$ is optimal by Lemma~\ref{lem:dopt-sharp} in Appendix~\ref{app:proofs}. At the boundary step-size $\gamma=1$, the singularity of the curvature matrix is determined by the essential design points, as shown below.
\begin{proposition}[Singular curvature in D-optimal design]\label{prop:dopt-singular}
Suppose Assumption~\ref{ass:dopt} holds, let $h$ be given by \eqref{eq:poisson-burg}, and set $\gamma=1$. Then:
\begin{enumerate}[label=(\textbf{\alph*}),font=\normalfont\bfseries,leftmargin=0.7cm]
\item\label{prop:dopt-singular:b} an index $i$ is essential if and only if $\ell_i(x)=1$ for some (equivalently, every) $x\in C$;

\item\label{prop:dopt-singular:a} for every $x\in C$, $\Qmap(x)=\mathrm{Diag}(x)^{-1}\bigl(I-G(x)\circ G(x)\bigr)\mathrm{Diag}(x)^{-1}\succeq0$, $\ker\Qmap(x)=E_e$, and $\rank\Qmap(x)=n-|I_e|$. Thus $\Qmap(x)$ is singular if and only if some design point is essential. If $n=m$, then $\Qmap\equiv0$;

\item\label{prop:dopt-singular:c} every essential index is exact with $\alpha_i=0$: there is a positive function $\kappa_i$ of $x_{-i}$ with $f(x)=-\log x_i-\log\kappa_i(x_{-i})$. Hence $a_\gamma$, $c_\gamma$, and $\BFBE$ do not depend on $x_i$ for $i\in I_e$;
\item\label{prop:dopt-singular:d} if $g$ is proper, lsc, and bounded below, $\dom g$ is bounded, and $\dom g\cap C\neq\emptyset$ (for instance, $g=\delta_\Delta$), then Assumption~\ref{ass:local} holds on $U=C$.
\end{enumerate}
\end{proposition}
\begin{proof}
See Appendix~\ref{app:proofs}.
\end{proof}

An essential design point must receive positive weight in every design with a nonsingular information matrix. Under Assumption~\ref{ass:local} on $U\subseteq C$, Proposition~\ref{prop:dopt-singular}~\ref{prop:dopt-singular:a} and Theorem~\ref{thm:pointwise-diff} imply that $\BFBE$ is differentiable at $x\in U$ if and only if any two points of $\Tmap(x)$ differ only in essential coordinates. If $n=m$, every design point is essential, and $\BFBE$ is constant on $C$ by Proposition~\ref{prop:dopt-singular}~\ref{prop:dopt-singular:c}, illustrating the zero-rank regime of Example~\ref{ex:zero-rank}.

In the following two cases, Assumption~\ref{ass:local} holds on $U=C$ by Proposition~\ref{prop:dopt-singular}~\ref{prop:dopt-singular:d}. For the classical choice $g=\delta_\Delta$, the function $\psi_\gamma=h+\delta_\Delta$ is strictly convex, so $\Tmap$ is single-valued and $\BFBE\in\mathcal C^1(C)$ by Proposition~\ref{prop:strict-convex}. Since $\Qmap$ is smooth and has constant rank, with $P_x=P_{E_e^\perp}$, Theorem~\ref{thm:projected-regularity} further implies that $\BFBE\in\mathcal C^2(C)$ if and only if the nonessential components of $\Tmap$ are continuously differentiable on $C$.
For exact designs with $N$ runs, consider $g=\delta_{\Delta_N}$, where $\Delta_N:=\Delta\cap\frac1N\mathbb Z^n$ and $N\ge n$, so that $\Delta_N\cap C\neq\emptyset$. Since $\dom h=C$, the forward--backward solutions lie in $\Delta_N\cap C$, that is, every design point receives at least one run. Although $\Tmap(x)$ may contain several designs, $\BFBE$ is differentiable at $x$ precisely when these designs differ only in their essential weights.

\subsection{{\bf Degenerate kernels}}\label{subsec:degenerate}

In the previous applications, singular curvature arises at the boundary step-size. When the Hessian of the kernel $h$ is singular, $\Qmap$ may also be singular within the classical regime $0<\gamma<1/L$, even when the effective kernel $\widehat h_\gamma$ is Legendre.

\subsubsection{{\bf Homogeneous quartic problems: the origin}}\label{subsec:quartic}

Let $a_1,\dots,a_N\in\R^n$ be not all zero, let $\sigma\in\{-1,+1\}$, and consider
\begin{equation}\label{eq:quartic-problem}
\min_{x\in\R^n}\ f(x)+g(x),
\quad
f(x):=\frac{\sigma}{4}\sum_{k=1}^N\inner{a_k}{x}^4.
\end{equation}
With $\sigma=-1$ and $g=\delta_{\mathbb S^{n-1}}$, this problem is related to kurtosis-based independent component analysis for whitened data \cite{HyvarinenOja2000} and $\ell^4$-norm maximization in complete dictionary learning \cite{ZhaiYangLiaoWrightMa2020}. Since $\nabla^2f(0)=0$, we consider the pure quartic kernel
\begin{equation}\label{eq:quartic-kernel}
h(x):=\frac14\|x\|^4,\quad
\nabla h(x)=\|x\|^2x,\quad
\nabla^2h(x)=\|x\|^2I+2xx^\top,
\end{equation}
which is a Legendre kernel on $C=\R^n$ with $\nabla^2h(0)=0$. Relative smoothness of quartic objectives with respect to $\frac14\|x\|^4+\frac12\|x\|^2$ has been studied in \cite[Lemma~5.1]{BolteSabachTeboulleVaisbourd2018} and \cite[Proposition~2.1]{LuFreundNesterov2018}. In the homogeneous case, the quadratic term can be omitted.

\begin{lemma}[Relative smoothness with respect to the pure quartic kernel]\label{lem:quartic-relsmooth}
Let
\begin{equation}\label{eq:quartic-L}
L:=3\,\lambda_{\max}\Bigl(\sum_{k=1}^N\|a_k\|^2a_ka_k^\top\Bigr)\le3\sum_{k=1}^N\|a_k\|^4.
\end{equation}
Then $Lh\pm f$ are convex on $\R^n$.
\end{lemma}
\begin{proof}
Since $\nabla^2f(x)=3\sigma\sum_k\inner{a_k}{x}^2a_ka_k^\top$ and $\inner{a_k}{x}^2\le\|a_k\|^2\|x\|^2$, we have $|\inner{\nabla^2f(x)d}{d}|\le L\|x\|^2\|d\|^2\le L\inner{\nabla^2h(x)d}{d}$.
\end{proof}

\begin{proposition}[Singular curvature inside the classical regime]\label{prop:quartic-singular}
Let $h$ and $L$ be as above, and let $0<\gamma<1/L$ if $\sigma=+1$, or $\gamma>0$ if $\sigma=-1$. Then:
\begin{enumerate}[label=(\textbf{\alph*}),font=\normalfont\bfseries,leftmargin=0.7cm]
\item\label{prop:quartic-singular:a} $\Qmap(tx)=t^2\Qmap(x)$, $\Qmap(0)=0$, and $\Qmap(x)\succeq\mu\|x\|^2I\succ0$ for $x\neq0$, where $\mu:=\gamma^{-1}-L$ if $\sigma=+1$ and $\mu:=\gamma^{-1}$ if $\sigma=-1$;
\item\label{prop:quartic-singular:b} $\widehat h_\gamma=\gamma^{-1}h-f$ is a Legendre kernel on $\R^n$ with $\nabla^2\widehat h_\gamma=\Qmap$;
\item\label{prop:quartic-singular:c} if $g$ is proper, lsc, and bounded below, then Assumption~\ref{ass:local} holds on $\R^n$, $\BFBE$ is differentiable at $0$ with $\nabla\BFBE(0)=0$ whatever $\Tmap(0)$ is, and at $x\neq0$ it is differentiable if and only if $\Tmap(x)$ is a singleton;
\item\label{prop:quartic-singular:d} if $g=\delta_{\mathbb S^{n-1}}$, then $\Tmap(0)=\mathbb S^{n-1}$.
\end{enumerate}
\end{proposition}
\begin{proof}
\ref{prop:quartic-singular:a} Both $\nabla^2f$ and $\nabla^2h$ are homogeneous of degree two. By Lemma~\ref{lem:quartic-relsmooth} for $\sigma=+1$, and by $\nabla^2f\preceq0$ for $\sigma=-1$, we obtain $\Qmap\succeq\mu\nabla^2h\succeq\mu\|x\|^2I$.
\\
\ref{prop:quartic-singular:b} By \ref{prop:quartic-singular:a}, the restriction of $\widehat h_\gamma$ to any nonconstant line has a positive second derivative except possibly at one point. Hence $\widehat h_\gamma$ is strictly convex. Since it is continuously differentiable on $\R^n$, it is a Legendre kernel.
\\
\ref{prop:quartic-singular:c} For every compact set $K\subseteq\R^n$, let $R_K:=\max_{x\in K}\|a_\gamma(x)\|$. Then
\[
\psi_\gamma(z)-\inner{a_\gamma(x)}{z}
\geq\inf g+\frac{1}{4\gamma}\|z\|^4-R_K\|z\|,
\quad\forall x\in K,\quad\forall z\in\R^n.
\]
Since the right-hand side is level-bounded in $z$, Lemma~\ref{lem:app-wellposed} ensures that Assumption~\ref{ass:local} holds on $\R^n$. The differentiability characterization follows from Theorem~\ref{thm:pointwise-diff} and Assertion~\ref{prop:quartic-singular:a}.
\\
\ref{prop:quartic-singular:d} Since $f(0)=0$, $\nabla f(0)=0$, and $D_h(z,0)=\frac14\|z\|^4$, the forward--backward model at $0$ takes the constant value $1/(4\gamma)$ on $\mathbb S^{n-1}$ and $+\infty$ elsewhere. Hence $\Tmap(0)=\mathbb S^{n-1}$.
\end{proof}
Under Assumption~\ref{ass:local}, Proposition~\ref{prop:quartic-singular} shows that differentiability of the BFBE does not require single-valuedness of the forward--backward mapping, even when both $h$ and $\widehat h_\gamma$ are Legendre kernels. In particular, at the origin, the BFBE is differentiable although the forward--backward solution set may be the entire unit sphere. Since the rank of $\Qmap$ changes from $n$ away from the origin to $0$ at the origin, the constant-rank assumptions of Theorems~\ref{thm:tangential-conjugate} and~\ref{thm:projected-regularity} fail on every neighborhood of the origin.

\subsubsection{{\bf Separable power kernels: the sparse points}}\label{subsec:power}

For $p>2$, the separable power kernel
\begin{equation}\label{eq:power-kernel}
h(x):=\frac1p\sum_{i=1}^n|x_i|^p,
\quad
\nabla^2h(x)=(p-1)\,\mathrm{Diag}\bigl(|x_i|^{p-2}\bigr),
\end{equation}
is a Legendre kernel of class $\mathcal C^2$ on $C=\R^n$, and its Hessian is singular exactly at \textit{sparse} points, that is, points with a zero coordinate. We write $\operatorname{supp}(x):=\{i:x_i\neq0\}$ and $\|x\|_0:=|\operatorname{supp}(x)|$. We impose the following two-sided curvature bound, which ensures that the curvature of $f$ vanishes along the same coordinate directions as that of $h$. This leads to the following model class.

\begin{assumption}[Separable power model]\label{ass:power}
The smooth term is separable, $f(x)=\sum_if_i(x_i)$ with $f_i\in\mathcal C^2(\R)$, and there is $L\ge0$ such that $|f_i''(t)|\le L(p-1)|t|^{p-2}$ for all $t\in\R$ and all $i$.
\end{assumption}

This assumption covers the pure Bregman--Moreau case $f\equiv0$, linear objectives, and power penalties $f_i(t)=\frac{\beta_i}{p}|t|^p+c_it$ with $|\beta_i|\le L$. Typical nonsmooth terms promote a sparse or discrete structure, for example $\lambda\|x\|_1$, $\lambda\|x\|_0$, or $\delta_{\{-1,1\}^n}$.

\begin{proposition}[Curvature at sparse points]\label{prop:power-singular}
Suppose Assumption~\ref{ass:power} holds, let $h$ be given by \eqref{eq:power-kernel}, and let $0<\gamma<1/L$, with $1/0:=+\infty$. Then:
\begin{enumerate}[label=(\textbf{\alph*}),font=\normalfont\bfseries,leftmargin=0.7cm]
\item\label{prop:power-singular:a} $f$ is $L$-smooth relative to $h$, and $\widehat h_\gamma$ is a Legendre kernel on $\R^n$;
\item\label{prop:power-singular:b} $\Qmap(x)=\mathrm{Diag}\bigl(\gamma^{-1}(p-1)|x_i|^{p-2}-f_i''(x_i)\bigr)$ and $\ker\Qmap(x)=\spann\{e_i:x_i=0\}$, so that $\rank\Qmap(x)=\|x\|_0$;
\item\label{prop:power-singular:c} if $g$ is proper, lsc, and bounded below, then Assumption~\ref{ass:local} holds on $\R^n$. Moreover, $\BFBE$ is differentiable at $x$ if and only if any two points of $\Tmap(x)$ coincide on $\operatorname{supp}(x)$, and $\partial_i\BFBE(x)=0$ for $i\notin\operatorname{supp}(x)$ at every point of differentiability;
\item\label{prop:power-singular:d} If, in addition to the assumptions in Assertion~\ref{prop:power-singular:c}, $g=\sum_i g_i$ is separable, then $\BFBE$ is differentiable at $x$ if and only if $T_i(x)$ is a singleton for every $i\in\operatorname{supp}(x)$, where $\Tmap(x)=\prod_iT_i(x)$.
\end{enumerate}
\end{proposition}
\begin{proof}
See Appendix~\ref{app:proofs}.
\end{proof}

\begin{example}[Smoothing a sign constraint]\label{ex:power-binary}
Let $f\equiv0$, $g=\delta_{\{-1,1\}^n}$, and $\gamma>0$, and let $h$ be given by \eqref{eq:power-kernel}. By Assertion~\ref{prop:power-singular:c} of Proposition~\ref{prop:power-singular}, Assumption~\ref{ass:local} holds on $\R^n$. For $z_i\in\{-1,1\}$, we have
\[
D_{h_i}(z_i,x_i)=\frac1p+\frac{p-1}{p}|x_i|^p-|x_i|^{p-2}x_iz_i.
\]
Consequently,
\[
T_i(x)=
\begin{cases}
\{\operatorname{sign}(x_i)\},&x_i\neq0,\\
\{-1,1\},&x_i=0.
\end{cases}
\]
Hence $\Tmap(x)$ has $2^{n-\|x\|_0}$ elements. Nevertheless, by Assertion~\ref{prop:power-singular:d} of Proposition~\ref{prop:power-singular}, the Bregman--Moreau envelope is continuously differentiable on $\R^n$ (see also Remark~\ref{rem:bregman-moreau}). Indeed,
\[
\BFBE(x)=\frac1\gamma\sum_{i=1}^n\left(\frac1p+\frac{p-1}{p}|x_i|^p-|x_i|^{p-1}\right),
\]
and
\[
\partial_i\BFBE(x)=\frac{p-1}{\gamma}|x_i|^{p-2}\bigl(x_i-\operatorname{sign}(x_i)\bigr),
\]
where $\operatorname{sign}(0):=0$. For $p=2$, the corresponding Euclidean Moreau envelope is $\frac1{2\gamma}\dist(x,\{-1,1\}^n)^2$, which is not differentiable on the coordinate hyperplanes. Thus, for $p>2$, the degeneracy of the kernel removes the nondifferentiability associated with nonunique projections.
\end{example}

The singular set $\{x:\|x\|_0<n\}$ is the union of the coordinate hyperplanes. The constant-rank assumption therefore holds on every open orthant, where Theorem~\ref{thm:tangential-conjugate} applies. If the BFBE is differentiable throughout an open orthant, Theorem~\ref{thm:projected-regularity} also applies there. In contrast, the pointwise characterization of Theorem~\ref{thm:pointwise-diff} remains applicable on the coordinate hyperplanes.

The following example illustrates how the choice of kernel affects the regularity of the forward--backward envelope while preserving the forward--backward mapping.

\begin{figure}[hbpt!]
\centering
\begin{subfigure}[t]{0.48\textwidth}
\centering
\includegraphics[width=\linewidth]{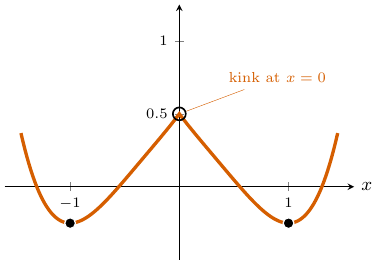}
\caption{Euclidean FBE, $h=\tfrac12x^2$}
\label{fig:fbe}
\end{subfigure}\hfill
\begin{subfigure}[t]{0.48\textwidth}
\centering
\includegraphics[width=\linewidth]{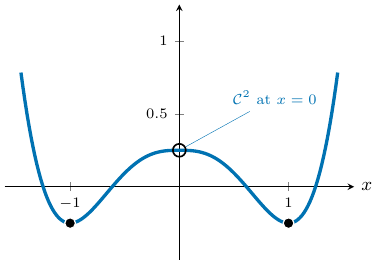}
\caption{BFBE, $h=\tfrac14x^4$}
\label{fig:bfbe}
\end{subfigure}
\caption{Euclidean and Bregman forward--backward envelopes of $\varphi(x)=-\frac14x^4+\delta_{\{-1,1\}}(x)$ with $\gamma=1$ (Example~\ref{ex:fbe-vs-bfbe}). Both envelopes have the same forward--backward mapping and the same minimizers $\pm1$. The Euclidean envelope is nondifferentiable at the origin, whereas the quartic BFBE is of class $\mathcal C^2$.}\label{fig:fbe-vs-bfbe}
\end{figure}

\begin{example}[Euclidean versus Bregman envelope]\label{ex:fbe-vs-bfbe}
Let $n=1$, $\gamma=1$, $g=\delta_{\{-1,1\}}$, and $f(x)=-\frac14x^4$. We compare the Euclidean and quartic kernels, both satisfying Assumption~\ref{ass:local} on $\R$.

\smallskip
\noindent\textbf{Case (i): Euclidean kernel.}
Let $h(x)=\frac12x^2$. For $z\in\{-1,1\}$, the forward--backward model is
\[
M_\gamma(z;x)=\frac{1+x^2}{2}+\frac34x^4-zx(1+x^2).
\]
Consequently,
\[
T_h^{f,g}(x)=
\begin{cases}
\{\operatorname{sign}(x)\},&x\neq0,\\
\{-1,1\},&x=0,
\end{cases}
\quad
\varphi_h^{f,g}(x)=\frac{1+x^2}{2}+\frac34x^4-|x|(1+x^2).
\]
Since $Q_h^f(x)=1+3x^2>0$, Corollary~\ref{cor:projected}~\ref{cor:projected:c} shows that the envelope is not differentiable at $0$.

\smallskip
\noindent\textbf{Case (ii): Quartic kernel.}
Let $h(x)=\frac14x^4$. For $z\in\{-1,1\}$, the forward--backward model is
\[
M_\gamma(z;x)=\frac14+\frac32x^4-2x^3z.
\]
Thus, the forward--backward mapping is the same as in Case (i), whereas
\[
\varphi_h^{f,g}(x)=\frac14+\frac32x^4-2|x|^3.
\]
Since $Q_h^f(x)=6x^2$ vanishes at $x=0$, Corollary~\ref{cor:projected}~\ref{cor:projected:d} gives differentiability at the origin with zero gradient. Moreover,
\[
\nabla\varphi_h^{f,g}(x)=6x(x^2-|x|),
\qquad
\nabla^2\varphi_h^{f,g}(x)=18x^2-12|x|.
\]
Hence the envelope is of class $\mathcal C^2$ on $\R$.

As illustrated in Figure~\ref{fig:fbe-vs-bfbe}, both envelopes coincide with $\varphi$ at its minimizers $\pm1$ and have the same forward--backward mapping. However, the degeneracy of the quartic kernel removes the nondifferentiability at the origin.
\end{example}

\section{The BELLA algorithm up to the boundary step-size}\label{sec:BELLA}
This section extends BELLA, the Bregman forward--backward linesearch method of \cite{Ahookhosh21}, to the boundary step-size $\gamma=1/L_f$. BELLA uses the BFBE as a merit function and safeguards its linesearch by the forward--backward step. Its sufficient-decrease mechanism relies on the estimate
\[
\BFBE(x)-\varphi(\ov x)\geq\frac{1-\gamma L_f}{\gamma}D_h(\ov x,x),\quad \ov x\in\Tmap(x),
\]
which becomes trivial at $\gamma=1/L_f$. By using an exact expression for the decrease, we extend the method to $0<\gamma\leq1/L_f$ and show that, for every limit point $(x^\star,\ov x^\star)$ of $(x^k,\ov x^k)$ with $x^\star\in C$, the point $\ov x^\star$ is critical, without requiring differentiability of the BFBE or nonsingularity of $\Qmap$.

Throughout this section, we write $L:=L_f$ and define the effective kernel
\[
\widehat h_\gamma:=\frac1\gamma h-f\quad\text{on }C.
\]
By \eqref{eq:a-psi-c} and \eqref{eq:Da}, we have $\nabla\widehat h_\gamma=a_\gamma$ and $\nabla^2\widehat h_\gamma=\Qmap$.

\begin{assumption}[BELLA setting]\label{ass:BELLA}
Let $h$ be a Legendre kernel and $g$ be proper and lsc. Suppose that:
\begin{enumerate}[label=(\textbf{\alph*}),font=\normalfont\bfseries,leftmargin=0.7cm]
\item\label{ass:BELLA:a} $Lh-f$ is convex on $C$ for some $L>0$, and $0<\gamma\leq1/L$;
\item\label{ass:BELLA:b} Assumption~\ref{ass:local} holds on $U=C$, and $\Tmap(x)\subseteq C$ for every $x\in C$;
\item\label{ass:BELLA:c} $\inf_C\varphi>-\infty$.
\end{enumerate}
\end{assumption}
The interiority condition $\Tmap(C)\subseteq C$ in Assumption~\ref{ass:BELLA}~\ref{ass:BELLA:b} is also required in \cite{Ahookhosh21}. It holds automatically when $\dom h$ is open. For the entropy kernel, see Remark~\ref{rem:kl-interpretation}~\ref{rem:kl-interpretation:c}. Moreover, by Assumption~\ref{ass:BELLA}~\ref{ass:BELLA:a},
$\widehat h_\gamma=(\gamma^{-1}-L)h+(Lh-f)$ is convex on $C$, and hence $\Qmap(x)\succeq0$ for every $x\in C$.

\begin{lemma}[Exact decrease]\label{lem:exact-decrease}
Suppose Assumption~\ref{ass:BELLA} holds, and let $x\in C$ and $\ov x\in\Tmap(x)$. Then:
\begin{enumerate}[label=(\textbf{\alph*}),font=\normalfont\bfseries,leftmargin=0.7cm]
\item\label{lem:exact-decrease:a} the envelope satisfies
\begin{equation}\label{eq:exact-decrease}
\BFBE(\ov x)\le\varphi(\ov x)=\BFBE(x)-D_{\widehat h_\gamma}(\ov x,x);
\end{equation}
\item\label{lem:exact-decrease:b} $D_{\widehat h_\gamma}(\ov x,x)\ge\bigl(\gamma^{-1}-L\bigr)D_h(\ov x,x)\ge0$, so \eqref{eq:exact-decrease} refines the bound above and remains informative for $\gamma=1/L$;
\item\label{lem:exact-decrease:c} 
for every $y\in C$, we have $D_{\widehat h_\gamma}(y,x)=0$ if and only if $a_\gamma(y)=a_\gamma(x)$ if and only if $y-x\in\ker\Qmap(w)$ for every $w\in[x,y]$.
\item\label{lem:exact-decrease:d} if $a_\gamma(\ov x)=a_\gamma(x)$, then $\ov x$ is a critical point of $\varphi$, namely $0\in\nabla f(\ov x)+\widehat\partial g(\ov x)$.
\end{enumerate}
\end{lemma}
\begin{proof}
\ref{lem:exact-decrease:a} Since $\BFBE(x)=M_\gamma(\ov x;x)$, the definitions \eqref{eq:model} and \eqref{eq:bregman-distance} give
\[
\BFBE(x)-\varphi(\ov x)
=\frac1\gamma D_h(\ov x,x)-\bigl(f(\ov x)-f(x)-\inner{\nabla f(x)}{\ov x-x}\bigr)
=D_{\widehat h_\gamma}(\ov x,x),
\]
because the Bregman distance is linear in its generating function. Moreover, choosing $z=y$ in \eqref{eq:model} shows that $\BFBE(y)\le\varphi(y)$ for every $y\in C$.
\\
\ref{lem:exact-decrease:b} The difference $D_{\widehat h_\gamma}-(\gamma^{-1}-L)D_h=D_{Lh-f}$ is nonnegative because $Lh-f$ is convex.
\\
\ref{lem:exact-decrease:c} 
Let $v:=y-x$. By Taylor's formula,
\[
D_{\widehat h_\gamma}(y,x)=\int_0^1(1-t)\inner{\Qmap(x+tv)v}{v}\,dt.
\]
Since $\Qmap$ is continuous and positive semidefinite, this integral vanishes if and only if $\Qmap(x+tv)v=0$ for every $t\in[0,1]$. In this case,
\[
a_\gamma(y)-a_\gamma(x)=\int_0^1\Qmap(x+tv)v\,dt=0.
\]
Conversely, if $a_\gamma(y)=a_\gamma(x)$, then
\[
D_{\widehat h_\gamma}(y,x)+D_{\widehat h_\gamma}(x,y)
=\inner{a_\gamma(y)-a_\gamma(x)}{y-x}=0.
\]
Since both Bregman distances are nonnegative, $D_{\widehat h_\gamma}(y,x)=0$.
\\
\ref{lem:exact-decrease:d} By \eqref{eq:model-dual-form}, $\ov x$ minimizes $z\mapsto\psi_\gamma(z)-\inner{a_\gamma(x)}{z}$. The Fermat rule and the smooth sum rule at $\ov x\in C$ give $a_\gamma(x)\in\widehat\partial g(\ov x)+\gamma^{-1}\nabla h(\ov x)$. Substituting $a_\gamma(x)=a_\gamma(\ov x)=\gamma^{-1}\nabla h(\ov x)-\nabla f(\ov x)$ yields $-\nabla f(\ov x)\in\widehat\partial g(\ov x)$.
\end{proof}

Lemma~\ref{lem:exact-decrease}~\ref{lem:exact-decrease:c} links the decrease measure to the geometry of Section~\ref{sec:differentiability}. The quantity $D_{\widehat h_\gamma}(\ov x,x)$ vanishes only when $\ov x-x$ points along directions in which $\widehat h_\gamma$ is affine. These directions lie in $\ker\Qmap$, the directions that are invisible to the envelope. 
This motivates the following variant of BELLA, which allows the boundary step-size and uses $D_{\widehat h_\gamma}$ instead of $D_h$ in the stopping and acceptance tests.
\begin{algorithm}[t]
\caption{BELLA under singular curvature}\label{alg:BELLA-singular}
\begin{algorithmic}[1]
\Require $x^0\in C$, $\gamma\in(0,1/L]$, $\sigma\in(0,1)$, $\beta\in(0,1)$, $\varepsilon\ge0$
\For{$k=0,1,2,\dots$}
\State Choose $\ov x^k\in\Tmap(x^k)$ and set $\Delta_k:=D_{\widehat h_\gamma}(\ov x^k,x^k)$
\If{$\Delta_k\le\varepsilon$}
\State \Return $\ov x^k$
\EndIf
\State Choose a direction $d^k$ with $x^k+d^k\in C$ \Comment{default: Remark~\ref{rem:BELLA-direction}}
\State Set $\tau_k:=1$
\While{$\BFBE\bigl((1-\tau_k)\ov x^k+\tau_k(x^k+d^k)\bigr)>\BFBE(x^k)-\sigma\Delta_k$}
\State $\tau_k\gets\beta\tau_k$
\EndWhile
\State $x^{k+1}:=(1-\tau_k)\ov x^k+\tau_k(x^k+d^k)$
\EndFor
\end{algorithmic}
\end{algorithm}

\begin{proposition}[Well-definedness and decrease]\label{prop:BELLA-decrease}
Suppose Assumption~\ref{ass:BELLA} holds. Then Algorithm~\ref{alg:BELLA-singular} is well defined, and $x^k\in C$ for every $k$. The linesearch terminates after finitely many backtracks, and
\begin{equation}\label{eq:BELLA-decrease}
\BFBE(x^{k+1})\le\BFBE(x^k)-\sigma D_{\widehat h_\gamma}(\ov x^k,x^k).
\end{equation}
Consequently, $\{\BFBE(x^k)\}$ is nonincreasing and bounded below by $\inf_C\varphi$. If the algorithm generates an infinite sequence, then
\begin{equation}\label{eq:BELLA-summable}
\sum_{k=0}^\infty D_{\widehat h_\gamma}(\ov x^k,x^k)<\infty.
\end{equation}
In particular, if $\varepsilon>0$, the algorithm terminates after finitely many iterations.
\end{proposition}
\begin{proof}
Suppose $x^k\in C$. By Assumption~\ref{ass:BELLA}~\ref{ass:BELLA:b}, $\ov x^k\in\Tmap(x^k)\subseteq C$. Since $x^k+d^k\in C$ and $C$ is convex, every trial point lies in $C$. If the algorithm does not terminate at iteration $k$, then $\Delta_k>\varepsilon\geq0$. The trial points converge to $\ov x^k$ as $\tau_k\downarrow0$. Since $\BFBE$ is continuous on $C$ by Theorem~\ref{thm:directional}, and \eqref{eq:exact-decrease} gives
\[
\BFBE(\ov x^k)\leq\BFBE(x^k)-\Delta_k<\BFBE(x^k)-\sigma\Delta_k,
\]
the acceptance test is satisfied for all sufficiently small $\tau_k>0$. Hence the linesearch terminates after finitely many backtracks, and \eqref{eq:BELLA-decrease} holds.
For every $x\in C$ and $\ov x\in\Tmap(x)$, \eqref{eq:exact-decrease} gives $\BFBE(x)\geq\varphi(\ov x)\geq\inf_C\varphi$. Thus, the envelope values are nonincreasing and bounded below. If the algorithm generates an infinite sequence, summing \eqref{eq:BELLA-decrease} yields
\[
\sigma\sum_{k=0}^{\infty}D_{\widehat h_\gamma}(\ov x^k,x^k)
\leq\BFBE(x^0)-\inf_C\varphi<\infty,
\]
which proves \eqref{eq:BELLA-summable}. Consequently, $\Delta_k\to0$. If $\varepsilon>0$, an infinite sequence would satisfy $\Delta_k>\varepsilon$ for every $k$, contradicting $\Delta_k\to0$. Hence the algorithm terminates after finitely many iterations.
\end{proof}

\begin{theorem}[Criticality of limit points]\label{thm:BELLA-limit}
Suppose Assumption~\ref{ass:BELLA} holds and Algorithm~\ref{alg:BELLA-singular} runs with $\varepsilon=0$. If the algorithm terminates at iteration $k$, then $\ov x^k$ is a fixed point of $\Tmap$ and a critical point of $\varphi$. Otherwise, every limit point $(x^\star,\ov x^\star)$ of $(x^k,\ov x^k)$ with $x^\star\in C$ satisfies:
\begin{enumerate}[label=(\textbf{\alph*}),font=\normalfont\bfseries,leftmargin=0.7cm]
\item\label{thm:BELLA-limit:a} $\ov x^\star\in\Tmap(x^\star)\subseteq C$, $a_\gamma(\ov x^\star)=a_\gamma(x^\star)$, and
$\varphi(\ov x^\star)=\BFBE(x^\star)=\lim_{k\to\infty}\BFBE(x^k)$. 

\item\label{thm:BELLA-limit:b} $\ov x^\star$ is a fixed point of $\Tmap$ and a critical point of $\varphi$, that is, $\ov x^\star\in\Tmap(\ov x^\star)$ and
$0\in\nabla f(\ov x^\star)+\widehat\partial g(\ov x^\star)$. 

\item\label{thm:BELLA-limit:c} $\ov x^\star-x^\star\in\ker\Qmap(w)$ for every $w\in[x^\star,\ov x^\star]$. In particular, $\Qmap(x^\star)(x^\star-\ov x^\star)=0$.

\item\label{thm:BELLA-limit:d} If $\widehat h_\gamma$ is strictly convex on $C$ (for instance, if $\gamma<1/L$), then $x^\star=\ov x^\star\in\Tmap(x^\star)$.
\end{enumerate}
\end{theorem}
\begin{proof}
If the algorithm terminates at iteration $k$, then $D_{\widehat h_\gamma}(\ov x^k,x^k)=0$. Assertions~\ref{lem:exact-decrease:c} and~\ref{lem:exact-decrease:d} of Lemma~\ref{lem:exact-decrease} give $a_\gamma(\ov x^k)=a_\gamma(x^k)$ and criticality of $\ov x^k$. By \eqref{eq:argmax-representation}, we have $\Tmap(\ov x^k)=\Tmap(x^k)$. Since $\ov x^k\in\Tmap(x^k)$, we obtain $\ov x^k\in\Tmap(\ov x^k)$.
Otherwise, let $(x^{k_j},\ov x^{k_j})\to(x^\star,\ov x^\star)$ with $x^\star\in C$. By the closed-graph property of $\Tmap$ in Lemma~\ref{lem:compact-reduction}, we have $\ov x^\star\in\Tmap(x^\star)\subseteq C$. Moreover, \eqref{eq:BELLA-summable} gives $D_{\widehat h_\gamma}(\ov x^k,x^k)\to0$. By continuity of $D_{\widehat h_\gamma}$ on $C\times C$, we obtain $D_{\widehat h_\gamma}(\ov x^\star,x^\star)=0$. Assertion~\ref{lem:exact-decrease:c} of Lemma~\ref{lem:exact-decrease} yields
\[
a_\gamma(\ov x^\star)=a_\gamma(x^\star),\qquad
\ov x^\star-x^\star\in\ker\Qmap(w),\quad\forall w\in[x^\star,\ov x^\star].
\]
This proves Assertion~\ref{thm:BELLA-limit:c}. By \eqref{eq:exact-decrease} and continuity of $\BFBE$, we also have
\[
\varphi(\ov x^\star)=\BFBE(x^\star)=\lim_{k\to\infty}\BFBE(x^k),
\]
which proves Assertion~\ref{thm:BELLA-limit:a}.
Since $a_\gamma(\ov x^\star)=a_\gamma(x^\star)$, \eqref{eq:argmax-representation} gives $\Tmap(\ov x^\star)=\Tmap(x^\star)$. Hence $\ov x^\star\in\Tmap(\ov x^\star)$. Criticality of $\ov x^\star$ follows from Assertion~\ref{lem:exact-decrease:d} of Lemma~\ref{lem:exact-decrease}. This proves Assertion~\ref{thm:BELLA-limit:b}.
Finally, if $\widehat h_\gamma$ is strictly convex, then $D_{\widehat h_\gamma}(\ov x^\star,x^\star)=0$ implies $\ov x^\star=x^\star$. Since $\ov x^\star\in\Tmap(x^\star)$, Assertion~\ref{thm:BELLA-limit:d} follows.
\end{proof}

Theorem~\ref{thm:BELLA-limit} requires neither differentiability of $\BFBE$, single-valuedness of $\Tmap$, nor a rank condition on $\Qmap$. At the boundary step-size, $x^\star$ and $\ov x^\star$ need not coincide. However, the forward--backward limit $\ov x^\star$ is a fixed point of $\Tmap$ and a critical point of $\varphi$. If $\widehat h_\gamma$ is strictly convex, the two limit points coincide.
\begin{remark}[Search directions and convergence]\label{rem:BELLA-direction}
\begin{enumerate}[label=(\textbf{\alph*}),font=\normalfont\bfseries,leftmargin=0.7cm]

\item\label{rem:BELLA-direction:a} \textit{Projected search direction.} Whenever $\BFBE$ is differentiable at $x^k$, Theorem~\ref{thm:pointwise-diff} gives $-\Qmap(x^k)^\dagger\nabla\BFBE(x^k)=P_{x^k}(\ov x^k-x^k)$. 
This motivates the search direction $d^k:=\theta_kP_{x^k}(\ov x^k-x^k)$, where $\theta_k\in(0,1]$ is chosen such that $x^k+d^k\in C$. Such a choice exists since $C$ is open. If $\Qmap(x^k)$ is nonsingular, the unscaled direction reduces to the usual forward--backward displacement $\ov x^k-x^k$. Moreover, since $\Qmap(x^k)\succeq0$, whenever $\nabla\BFBE(x^k)\neq0$, we have
\[
\inner{\nabla\BFBE(x^k)}{d^k}=-\theta_k\inner{\nabla\BFBE(x^k)}{\Qmap(x^k)^\dagger\nabla\BFBE(x^k)}<0.
\]
Thus, $d^k$ is a descent direction whenever $\nabla\BFBE(x^k)\neq0$. Quasi-Newton directions based on the residual $x^k-\ov x^k$, as in \cite{Ahookhosh21}, may also be used, provided $x^k+d^k\in C$.

\item \textit{Level-boundedness.} Under the assumptions of \cite[Proposition~4.3(iv)]{Ahookhosh21}, level-boundedness of $\varphi$ implies that of $\BFBE$. This implication need not hold under our assumptions, even when $\gamma<1/L$. Indeed, let $h(x)=\sqrt{1+x^2}$, $f=0$, and $g=\delta_{\{0\}}$. Then $\varphi$ is level-bounded, whereas
$\BFBE(x)=\frac1\gamma\left(1-\frac1{\sqrt{1+x^2}}\right)$ is not level-bounded. At the boundary step-size, the implication may fail even when $h$ is $1$-coercive. For example, if $h(x)=f(x)=x^2/2$, $g=0$, and $\gamma=L=1$, then $\varphi$ is level-bounded but $\BFBE\equiv0$.

\item \textit{Boundedness in Poisson denoising.} In the Poisson model with separable $g$, the direction in Assertion~\ref{rem:BELLA-direction:a} satisfies $d_i^k=0$ for every $i\in I^*$. Moreover, $\ov x_i^k\in T_i^*$, where $T_i^*$ is a fixed nonempty compact subset of $(0,\infty)$; see Remark~\ref{rem:poisson-interpretation}. Since
\[
x_i^{k+1}=(1-\tau_k)\ov x_i^k+\tau_k x_i^k,
\]
we obtain by induction
\[
x_i^k\in\conv{\{x_i^0\}\cup T_i^*}\subset(0,\infty).
\]
Hence the exact coordinates remain bounded and bounded away from zero. Only the remaining coordinates need to be controlled to ensure boundedness and interiority of the iterates.

\item \textit{Convergence qualifications.} Theorem~\ref{thm:BELLA-limit} establishes criticality of $\ov x^\star$ for every limit point $(x^\star,\ov x^\star)$ of $(x^k,\ov x^k)$ with $x^\star\in C$. Boundedness of the iterates, convergence of the whole sequence, and convergence rates in the general singular-curvature setting require further investigation.

\end{enumerate}
\end{remark}

\section{Conclusion}\label{sec:conclusion}

We studied differentiability and regularity of the Bregman forward--backward envelope (BFBE), including the Bregman--Moreau envelope as a special case (Remark~\ref{rem:bregman-moreau}), without imposing nonsingularity or positive semidefiniteness of the curvature matrix $\Qmap$. Under Assumption~\ref{ass:local}, for any $\gamma>0$, the BFBE is differentiable at $x$ if and only if
\[
\Tmap(x)-\Tmap(x)\subseteq\ker\Qmap(x),
\]
or, equivalently, if the orthogonal projection of $\Tmap(x)$ onto $\range\Qmap(x)$ is a singleton. This characterization reduces to single-valuedness of the forward--backward mapping when $\Qmap(x)$ is nonsingular. We also established subdifferential formulas and showed that differentiability of the BFBE throughout an open set implies continuous differentiability.
On constant-rank regions, the projected forward--backward solution is the gradient of the restricted conjugate of $g+\gamma^{-1}h$ on the local image of the dual map $a_\gamma$. Under appropriate regularity assumptions on $\Qmap$, the H\"older continuity and continuous differentiability of the projected mapping characterize the $\mathcal C_{\mathrm{loc}}^{1,\alpha}$ and $\mathcal C^2$ regularity of the BFBE, respectively. Continuity of the projected mapping may fail at points where the rank of $\Qmap$ changes, even when the BFBE is smooth.

Singular curvature arises at the boundary step-size in Kullback--Leibler linear inverse problems, Poisson image denoising, and D-optimal experimental design, and within the classical step-size regime for homogeneous quartic problems and separable power kernels. For these models, we provided explicit characterizations of the kernel of $\Qmap$, which determine when differentiability of the BFBE is compatible with multiple forward--backward solutions.

Finally, using the exact decrease identity, we extended the BELLA analysis to the boundary step-size $\gamma=1/L_f$. The resulting algorithm is well defined, and for every limit point $(x^\star,\ov x^\star)$ of $(x^k,\ov x^k)$ with $x^\star\in C$, the point $\ov x^\star$ is a fixed point of $\Tmap$ and a critical point of $\varphi$. These conclusions require neither differentiability of the BFBE nor a rank condition on $\Qmap$. Further investigations include boundedness of the iterates, convergence of the whole sequence, convergence rates, and the development of Newton-type methods based on the projected mapping.

\appendix

\section{Supplementary results and proofs for Section~\ref{sec:classes-examples}}\label{app:proofs}

\subsection{Kullback--Leibler linear inverse problems}

\begin{lemma}[Sharpness of the KL constant]\label{lem:kl-sharp}
Under Assumption~\ref{ass:kl}, if $L'h-f$ is convex on $C$ for some $L'\in\R$, then $L'\ge L$.
\end{lemma}
\begin{proof}
Convexity gives $\nabla^2f\preceq L'\nabla^2h$ on $C$. Fix $j^*\in J^*$, and for $\varepsilon\in(0,1)$ let $x^\varepsilon_{j^*}=1$ and $x^\varepsilon_j=\varepsilon$ for $j\neq j^*$. Testing with $d=e_{j^*}$ and using \eqref{eq:kl-chain} gives
\[
L'\ge\sum_{i:\,a_{ij^*}>0}\frac{a_{ij^*}^2}{\inner{a_i}{x^\varepsilon}}
\ \xrightarrow[\varepsilon\downarrow0]{}\ \sum_{i=1}^m a_{ij^*}=L,
\]
because $\inner{a_i}{x^\varepsilon}\to a_{ij^*}$ for every $i$ with $a_{ij^*}>0$.
\end{proof}

\begin{proof}[Proof of Proposition~\ref{prop:kl-singular}]
\ref{prop:kl-singular:a} The formula follows from \eqref{eq:Q} with $\gamma^{-1}=L$, \eqref{eq:kl-derivatives}, and $\nabla^2h(x)=\mathrm{Diag}(x)^{-1}$. Positive semidefiniteness is the last inequality in \eqref{eq:kl-chain}.
\\
\ref{prop:kl-singular:b} Fix $x\in C$ and $d\in\R^n$. By \eqref{eq:kl-chain},
\begin{equation}\label{eq:kl-quadratic-form}
\inner{\Qmap(x)d}{d}
=\sum_{j=1}^n\bigl(L-c_j\bigr)\frac{d_j^2}{x_j}
+\sum_{i=1}^m\Bigl(\sum_{j=1}^n a_{ij}\frac{d_j^2}{x_j}-\frac{\inner{a_i}{d}^2}{\inner{a_i}{x}}\Bigr).
\end{equation}
The terms of the first sum are nonnegative because $c_j\le L$. The terms of the second sum are nonnegative by the Cauchy--Schwarz inequality
\begin{equation}\label{eq:kl-cs}
\inner{a_i}{d}^2
=\Bigl(\sum_{j=1}^n\sqrt{a_{ij}x_j}\,\sqrt{\tfrac{a_{ij}}{x_j}}\,d_j\Bigr)^2
\le\inner{a_i}{x}\sum_{j=1}^n a_{ij}\frac{d_j^2}{x_j}.
\end{equation}
Since $\Qmap(x)\succeq0$, $d\in\ker\Qmap(x)$ if and only if every term in \eqref{eq:kl-quadratic-form} vanishes. Write $d=\mathrm{Diag}(x)u$. The first sum vanishes if and only if $u_j=0$ for $j\notin J^*$. The $i$-th term of the second sum vanishes if and only if equality holds in \eqref{eq:kl-cs}, that is, if and only if $u$ is constant on $S_i$. Hence $\ker\Qmap(x)=\mathrm{Diag}(x)\widetilde{\mathcal K}$, where
\[
\widetilde{\mathcal K}:=\{u:\ u_j=0\text{ for }j\notin J^*,\ u|_{S_i}\text{ is constant for all }i\}
\]
does not depend on $x$. If $u$ is constant on each $S_i$, then $u$ is constant along every path in $\mathcal G(A)$, hence on each $\mathcal C_l$. Conversely, each $S_i$ lies in a single $\mathcal C_l$. Thus $\widetilde{\mathcal K}=\mathcal K$. By symmetry, $\range\Qmap(x)=(\mathrm{Diag}(x)\mathcal K)^\perp=\mathrm{Diag}(x)^{-1}\mathcal K^\perp$, and $\dim\ker\Qmap(x)=\kappa(A)$ because $\mathrm{Diag}(x)$ is invertible.
\\
\ref{prop:kl-singular:c} By \ref{prop:kl-singular:b}, $\Qmap(x)$ is singular if and only if $\kappa(A)\ge1$. If all column sums are equal and $\mathcal G(A)$ is connected, then $\mathcal K=\spann\{\mathbf 1\}$ and $\mathrm{Diag}(x)\mathbf 1=x$.
\end{proof}

\subsection{D-optimal experimental design}

\begin{lemma}[Sharpness of the D-optimal constant]\label{lem:dopt-sharp}
Under Assumption~\ref{ass:dopt}, if $L'h-f$ is convex on $C$ for some $L'\in\R$, then $L'\ge1$.
\end{lemma}
\begin{proof}
By \eqref{eq:dopt-derivatives} and \eqref{eq:dopt-G},
\begin{equation}\label{eq:dopt-scaled-hessians}
\mathrm{Diag}(x)\nabla^2f(x)\mathrm{Diag}(x)=G(x)\circ G(x),
\quad
\mathrm{Diag}(x)\nabla^2h(x)\mathrm{Diag}(x)=I,
\end{equation}
so convexity of $L'h-f$ means $\lambda_{\max}(G(x)\circ G(x))\le L'$ on $C$. Fix $i$, and let $x^\varepsilon_i=1$ and $x^\varepsilon_j=\varepsilon$ for $j\neq i$. The Cauchy--Schwarz inequality $\|a_i\|^4\le(a_i^\top Ma_i)(a_i^\top M^{-1}a_i)$ gives
\[
\lambda_{\max}\bigl(G(x^\varepsilon)\circ G(x^\varepsilon)\bigr)\ge\ell_i(x^\varepsilon)^2
\ge\biggl(\frac{\|a_i\|^4}{\|a_i\|^4+\varepsilon\sum_{j\neq i}\inner{a_j}{a_i}^2}\biggr)^2\ \xrightarrow[\varepsilon\downarrow0]{}\ 1.
\]
\end{proof}

\begin{proof}[Proof of Proposition~\ref{prop:dopt-singular}]
\ref{prop:dopt-singular:b} Since $G(x)$ is an orthogonal projector, $\ell_i(x)=\|G(x)e_i\|^2$, so $\ell_i(x)=1$ if and only if $G(x)e_i=e_i$, that is, $e_i\in\range(\mathrm{Diag}(x)^{1/2}A^\top)=\mathrm{Diag}(x)^{1/2}\range A^\top$. Because $\mathrm{Diag}(x)^{1/2}$ is diagonal and invertible, this holds if and only if $e_i\in\range A^\top$, that is, if and only if some $y$ satisfies $\inner{a_i}{y}=1$ and $\inner{a_j}{y}=0$ for $j\neq i$. This is equivalent to $a_i\notin\spann\{a_j:j\neq i\}$, which does not involve $x$.
\\
\ref{prop:dopt-singular:a} The formula follows from \eqref{eq:Q} with $\gamma=1$ and \eqref{eq:dopt-scaled-hessians}. Since $0\preceq G\preceq I$, the Schur product theorem gives $(I-G)\circ G\succeq0$, hence
\begin{equation}\label{eq:dopt-schur}
G\circ G\preceq I\circ G=\mathrm{Diag}(\ell_1,\dots,\ell_n)\preceq I,
\end{equation}
and $\Qmap(x)\succeq0$. A vector $v$ lies in $\ker(I-G\circ G)$ if and only if both inequalities in \eqref{eq:dopt-schur} are equalities at $v$. Equality in the second one forces $v_i=0$ whenever $\ell_i(x)<1$, so $v\in E_e$ by \ref{prop:dopt-singular:b}. Conversely, if $i\in I_e$, then $Ge_i=e_i$, so $G_{ji}=\delta_{ji}$ and $(G\circ G)e_i=e_i$. Thus $\ker(I-G\circ G)=E_e$, and $\ker\Qmap(x)=\mathrm{Diag}(x)E_e=E_e$. If $n=m$, every index is essential.
\\
\ref{prop:dopt-singular:c} Fix $i\in I_e$ and write $M(x)=x_ia_ia_i^\top+B_i$ with $B_i:=\sum_{j\neq i}x_ja_ja_j^\top$. Since $a_i\notin\range B_i$, we have $\rank B_i\le m-1$, and the rank-one determinant formula gives
\[
\det M(x)=\det B_i+x_i\,a_i^\top\mathrm{adj}(B_i)a_i=x_i\,\kappa_i(x_{-i}),\quad \kappa_i(x_{-i}):=a_i^\top\mathrm{adj}(B_i)a_i>0.
\]
Hence $f(x)=h_i(x_i)-\log\kappa_i(x_{-i})$ with $h_i(t)=-\log t$, so $i$ is exact with $\alpha_i=0$ and $L=1$. Lemma~\ref{lem:exact-coords}\ref{lem:exact-coords:b} applies.
\\
\ref{prop:dopt-singular:d} Let $\dom g\subseteq\{z:\|z\|\le R\}$. For $z\in\dom g\cap C$, we have $-\sum_i\log z_i\ge-n\log R$ and $\inner{a_\gamma(x)}{z}\le R\,R_K$ with $R_K:=\max_K\|a_\gamma\|$. Hence Lemma~\ref{lem:app-wellposed} applies with $\omega_K:=\inf g-n\log R-R\,R_K+\delta_{\{\|z\|\le R\}}$.
\end{proof}

\subsection{Separable power kernels}

\begin{proof}[Proof of Proposition~\ref{prop:power-singular}]
\ref{prop:power-singular:a} The diagonal matrices $\nabla^2(Lh\mp f)(x)=\mathrm{Diag}\bigl(L(p-1)|x_i|^{p-2}\mp f_i''(x_i)\bigr)$ are positive semidefinite. Each summand of the separable function $\widehat h_\gamma=\sum_i(\gamma^{-1}h_i-f_i)$, where $h_i(t)=|t|^p/p$, has second derivative at least $(\gamma^{-1}-L)(p-1)|t|^{p-2}$. This vanishes only at $t=0$, so $\widehat h_\gamma$ is strictly convex. Since it is also differentiable on $\R^n$, it is a Legendre kernel.
\\
\ref{prop:power-singular:b} The formula follows from \eqref{eq:Q}. The $i$-th diagonal entry is at least $(\gamma^{-1}-L)(p-1)|x_i|^{p-2}>0$ if $x_i\neq0$. If $x_i=0$, the growth condition gives $f_i''(0)=0$, and the entry vanishes.
\\
\ref{prop:power-singular:c} Since $h(z)\ge\frac1pn^{1-p/2}\|z\|^p$ with $p>2$, Lemma~\ref{lem:app-wellposed} applies with $\omega_K(z)=\inf g+\gamma^{-1}h(z)-R_K\|z\|$ and $R_K:=\max_K\|a_\gamma\|$. The differentiability criterion is Theorem~\ref{thm:pointwise-diff} combined with \ref{prop:power-singular:b}. For $i\notin\operatorname{supp}(x)$, the $i$-th row of $\Qmap(x)$ vanishes, so \eqref{eq:gradient-general} gives $\partial_i\BFBE(x)=0$.
\\
\ref{prop:power-singular:d} If $g$ is separable, then $M_\gamma(\cdot\,;x)$ is a sum of functions of single variables, and the claim follows from \ref{prop:power-singular:c}.
\end{proof}

\section*{Declarations}

\paragraph{Funding.}
The authors were partially supported by the Research Foundation Flanders (FWO) research project G081222N and UA BOF DocPRO4 projects with IDs 46929 and 48996.

\bibliographystyle{spbasic}
\bibliography{references}

\begin{thebibliography}{49}
\providecommand{\natexlab}[1]{#1}
\providecommand{\url}[1]{{#1}}
\providecommand{\urlprefix}{URL }
\expandafter\ifx\csname urlstyle\endcsname\relax
  \providecommand{\doi}[1]{DOI~\discretionary{}{}{}#1}\else
  \providecommand{\doi}{DOI~\discretionary{}{}{}\begingroup
  \urlstyle{rm}\Url}\fi
\providecommand{\eprint}[2][]{\url{#2}}

\bibitem[{Ahookhosh et~al(2021{\natexlab{a}})Ahookhosh, Hien, Gillis, and
  Patrinos}]{Ahookhosh2021inertial}
Ahookhosh M, Hien LTK, Gillis N, Patrinos P (2021{\natexlab{a}}) A block
  inertial {B}regman proximal algorithm for nonsmooth nonconvex problems with
  application to symmetric nonnegative matrix tri-factorization. Journal of
  Optimization Theory and Applications 190(1):234--258

\bibitem[{Ahookhosh et~al(2021{\natexlab{b}})Ahookhosh, Hien, Gillis, and
  Patrinos}]{Ahookhosh2021multiblock}
Ahookhosh M, Hien LTK, Gillis N, Patrinos P (2021{\natexlab{b}}) Multi-block
  {B}regman proximal alternating linearized minimization and its application to
  orthogonal nonnegative matrix factorization. Computational Optimization and
  Applications 79(3):681--715

\bibitem[{Ahookhosh et~al(2021{\natexlab{c}})Ahookhosh, Themelis, and
  Patrinos}]{Ahookhosh21}
Ahookhosh M, Themelis A, Patrinos P (2021{\natexlab{c}}) A {B}regman
  forward-backward linesearch algorithm for nonconvex composite optimization:
  Superlinear convergence to nonisolated local minima. SIAM Journal on
  Optimization 31(1):653--685

\bibitem[{Bauschke et~al(2017)Bauschke, Bolte, and
  Teboulle}]{BauschkeBolteTeboulle2017}
Bauschke HH, Bolte J, Teboulle M (2017) A descent lemma beyond {L}ipschitz
  gradient continuity: First-order methods revisited and applications.
  Mathematics of Operations Research 42(2):330--348

\bibitem[{Bauschke et~al(2018)Bauschke, Dao, and
  Lindstrom}]{Bauschke2018Regularizing}
Bauschke HH, Dao MN, Lindstrom SB (2018) Regularizing with {B}regman--{M}oreau
  envelopes. SIAM Journal on Optimization 28(4):3208--3228

\bibitem[{Bauschke et~al(2019)Bauschke, Bolte, Chen, Teboulle, and
  Wang}]{Bauschke2019linear}
Bauschke HH, Bolte J, Chen J, Teboulle M, Wang X (2019) On linear convergence
  of non-{E}uclidean gradient methods without strong convexity and {L}ipschitz
  gradient continuity. Journal of Optimization Theory and Applications
  182(3):1068--1087

\bibitem[{Bertero and Boccacci(1998)}]{BerteroBoccacci1998}
Bertero M, Boccacci P (1998) Introduction to Inverse Problems in Imaging.
  Institute of Physics Publishing, Bristol

\bibitem[{Bertero et~al(2009)Bertero, Boccacci, Desider{\`a}, and
  Vicidomini}]{Bertero2009Poisson}
Bertero M, Boccacci P, Desider{\`a} G, Vicidomini G (2009) Image deblurring
  with {P}oisson data: From cells to galaxies. Inverse Problems 25(12):123006

\bibitem[{Bolte et~al(2018)Bolte, Sabach, Teboulle, and
  Vaisbourd}]{BolteSabachTeboulleVaisbourd2018}
Bolte J, Sabach S, Teboulle M, Vaisbourd Y (2018) First order methods beyond
  convexity and {L}ipschitz gradient continuity with applications to quadratic
  inverse problems. SIAM Journal on Optimization 28(3):2131--2151

\bibitem[{Byrne(1993)}]{Byrne1993SMART}
Byrne CL (1993) Iterative image reconstruction algorithms based on
  cross-entropy minimization. IEEE Transactions on Image Processing
  2(1):96--103

\bibitem[{Chen and Teboulle(1993)}]{ChenTeboulle1993}
Chen G, Teboulle M (1993) Convergence analysis of a proximal-like minimization
  algorithm using {B}regman functions. SIAM Journal on Optimization
  3(3):538--543

\bibitem[{Chen et~al(2020)Chen, Wang, and Planiden}]{ChenWangPlaniden2020}
Chen J, Wang X, Planiden C (2020) A proximal average for prox-bounded
  functions. SIAM Journal on Optimization 30(2):1366--1390

\bibitem[{Chen(2012)}]{Chen2012}
Chen X (2012) Smoothing methods for nonsmooth, nonconvex minimization.
  Mathematical Programming 134:71--99

\bibitem[{Clarke(1990)}]{Clarke90}
Clarke FH (1990) Optimization and Nonsmooth Analysis. Society for Industrial
  and Applied Mathematics

\bibitem[{Csisz{\'a}r(1991)}]{Csiszar1991}
Csisz{\'a}r I (1991) Why least squares and maximum entropy? {A}n axiomatic
  approach to inference for linear inverse problems. The Annals of Statistics
  19(4):2032--2066

\bibitem[{Dragomir et~al(2021)Dragomir, d'Aspremont, and
  Bolte}]{Dragomir2021quartic}
Dragomir RA, d'Aspremont A, Bolte J (2021) Quartic first-order methods for
  low-rank minimization. Journal of Optimization Theory and Applications
  189(2):341--363

\bibitem[{Engl et~al(1996)Engl, Hanke, and Neubauer}]{EnglHankeNeubauer1996}
Engl HW, Hanke M, Neubauer A (1996) Regularization of Inverse Problems. Kluwer
  Academic Publishers, Dordrecht

\bibitem[{Figueiredo and Bioucas-Dias(2010)}]{FigueiredoBioucasDias2010}
Figueiredo MAT, Bioucas-Dias JM (2010) Restoration of {P}oissonian images using
  alternating direction optimization. IEEE Transactions on Image Processing
  19(12):3133--3145

\bibitem[{Golub and Pereyra(1973)}]{GolubPereyra1973}
Golub GH, Pereyra V (1973) The differentiation of pseudo-inverses and nonlinear
  least squares problems whose variables separate. SIAM Journal on Numerical
  Analysis 10(2):413--432

\bibitem[{Hanzely et~al(2021)Hanzely, Richt{\'a}rik, and
  Xiao}]{HanzelyRichtarikXiao2021}
Hanzely F, Richt{\'a}rik P, Xiao L (2021) Accelerated {B}regman proximal
  gradient methods for relatively smooth convex optimization. Computational
  Optimization and Applications 79:405--440

\bibitem[{Hien et~al(2022)Hien, Phan, Gillis, Ahookhosh, and
  Patrinos}]{Hien2022block}
Hien LTK, Phan DN, Gillis N, Ahookhosh M, Patrinos P (2022) Block {B}regman
  majorization minimization with extrapolation. SIAM Journal on Mathematics of
  Data Science 4(1):1--25

\bibitem[{Hyv{\"a}rinen and Oja(2000)}]{HyvarinenOja2000}
Hyv{\"a}rinen A, Oja E (2000) Independent component analysis: Algorithms and
  applications. Neural Networks 13(4--5):411--430

\bibitem[{Kabgani and Ahookhosh(2025)}]{Kabganidiff}
Kabgani A, Ahookhosh M (2025) Moreau envelope and proximal-point methods under
  the lens of high-order regularization. Set-Valued and Variational Analysis
  33:47

\bibitem[{Kabgani and Ahookhosh(2026{\natexlab{a}})}]{Kabgani25itsdeal}
Kabgani A, Ahookhosh M (2026{\natexlab{a}}) {ItsDEAL}: Inexact two-level
  smoothing descent algorithms for weakly convex optimization. Computational
  Optimization and Applications pp 1--48

\bibitem[{Kabgani and Ahookhosh(2026{\natexlab{b}})}]{kabgani2025fundamental}
Kabgani A, Ahookhosh M (2026{\natexlab{b}}) On fundamental properties of
  high-order forward-backward envelope. Journal of Optimization Theory and
  Applications 210:14

\bibitem[{Kan and Song(2012)}]{Kan2012Moreau}
Kan C, Song W (2012) The {M}oreau envelope function and proximal mapping in the
  sense of the {B}regman distance. Nonlinear Analysis: Theory, Methods \&
  Applications 75(3):1385--1399

\bibitem[{Kiefer and Wolfowitz(1960)}]{KieferWolfowitz1960}
Kiefer J, Wolfowitz J (1960) The equivalence of two extremum problems. Canadian
  Journal of Mathematics 12:363--366

\bibitem[{Kiwiel(1997)}]{Kiwiel1997}
Kiwiel KC (1997) Proximal minimization methods with generalized {B}regman
  functions. SIAM Journal on Control and Optimization 35(4):1142--1168

\bibitem[{Latafat et~al(2022)Latafat, Themelis, Ahookhosh, and
  Patrinos}]{Latafat2022Finito}
Latafat P, Themelis A, Ahookhosh M, Patrinos P (2022) Bregman {F}inito/{MISO}
  for nonconvex regularized finite sum minimization without {L}ipschitz
  gradient continuity. SIAM Journal on Optimization 32(3):2230--2262

\bibitem[{Laude et~al(2020)Laude, Ochs, and Cremers}]{Laude2020Bregman}
Laude E, Ochs P, Cremers D (2020) Bregman proximal mappings and
  {B}regman--{M}oreau envelopes under relative prox-regularity. Journal of
  Optimization Theory and Applications 184:724--761

\bibitem[{Le et~al(2007)Le, Chartrand, and Asaki}]{LeChartrandAsaki2007}
Le T, Chartrand R, Asaki TJ (2007) A variational approach to reconstructing
  images corrupted by {P}oisson noise. Journal of Mathematical Imaging and
  Vision 27(3):257--263

\bibitem[{Lu et~al(2018)Lu, Freund, and Nesterov}]{LuFreundNesterov2018}
Lu H, Freund RM, Nesterov Y (2018) Relatively smooth convex optimization by
  first-order methods, and applications. SIAM Journal on Optimization
  28(1):333--354

\bibitem[{Moreau(1965)}]{Moreau65}
Moreau JJ (1965) Proximit{\'e} et dualit{\'e} dans un espace {H}ilbertien.
  Bulletin de la Soci{\'e}t{\'e} Math{\'e}matique de France 93:273--299

\bibitem[{Mukkamala et~al(2020)Mukkamala, Ochs, Pock, and
  Sabach}]{Mukkamala2020convex}
Mukkamala MC, Ochs P, Pock T, Sabach S (2020) Convex-concave backtracking for
  inertial {B}regman proximal gradient algorithms in nonconvex optimization.
  SIAM Journal on Mathematics of Data Science 2(3):658--682

\bibitem[{Oikonomidis et~al(2026)Oikonomidis, Laude, and
  Patrinos}]{Oikonomidis2026Regularity}
Oikonomidis K, Laude E, Patrinos P (2026) On the regularity of generalized
  conjugate functions, \doi{10.48550/arXiv.2604.04301}, arXiv:2604.04301

\bibitem[{Patrinos and Bemporad(2013)}]{patrinos2013proximal}
Patrinos P, Bemporad A (2013) Proximal {N}ewton methods for convex composite
  optimization. In: 52nd IEEE Conference on Decision and Control, IEEE, pp
  2358--2363

\bibitem[{Poliquin and Rockafellar(1996)}]{Poliquin96}
Poliquin RA, Rockafellar RT (1996) Prox-regular functions in variational
  analysis. Transactions of the American Mathematical Society 348:1805--1838

\bibitem[{Pukelsheim(2006)}]{Pukelsheim2006}
Pukelsheim F (2006) Optimal Design of Experiments, Classics in Applied
  Mathematics, vol~50. Society for Industrial and Applied Mathematics,
  Philadelphia, PA

\bibitem[{Rockafellar and Wets(2009)}]{Rockafellar09}
Rockafellar RT, Wets RJB (2009) Variational Analysis. Springer Berlin,
  Heidelberg

\bibitem[{Rudin(1976)}]{Rudin1976}
Rudin W (1976) Principles of Mathematical Analysis, 3rd edn. McGraw-Hill

\bibitem[{Stella et~al(2017)Stella, Themelis, and Patrinos}]{Stella17}
Stella L, Themelis A, Patrinos P (2017) Forward–backward quasi-{N}ewton
  methods for nonsmooth optimization problems. Computational Optimization and
  Applications 67:443--487

\bibitem[{Teboulle(2018)}]{Teboulle2018simplified}
Teboulle M (2018) A simplified view of first order methods for optimization.
  Mathematical Programming 170(1):67--96

\bibitem[{Themelis and Wang(2025)}]{ThemelisWang2025}
Themelis A, Wang Z (2025) On the natural domain of {B}regman operators,
  arXiv:2506.00465

\bibitem[{Themelis et~al(2018)Themelis, Stella, and Patrinos}]{Themelis18}
Themelis A, Stella L, Patrinos P (2018) Forward-backward envelope for the sum
  of two nonconvex functions: Further properties and nonmonotone linesearch
  algorithms. SIAM Journal on Optimization 28:2274--2303

\bibitem[{Todd(2016)}]{Todd2016}
Todd MJ (2016) Minimum-Volume Ellipsoids: Theory and Algorithms. Society for
  Industrial and Applied Mathematics, Philadelphia, PA

\bibitem[{Vardi et~al(1985)Vardi, Shepp, and Kaufman}]{VardiSheppKaufman1985}
Vardi Y, Shepp LA, Kaufman L (1985) A statistical model for positron emission
  tomography. Journal of the American Statistical Association 80(389):8--20

\bibitem[{Wang and Bauschke(2022)}]{WangBauschke2021}
Wang X, Bauschke HH (2022) The {Bregman} proximal average. SIAM Journal on
  Optimization 32(2):1379--1401

\bibitem[{Wang and Themelis(2026)}]{wang2026bregman}
Wang Z, Themelis A (2026) Bregman level proximal subdifferentials and new
  characterizations of {B}regman proximal operators. Set-Valued and Variational
  Analysis 34:25

\bibitem[{Zhai et~al(2020)Zhai, Yang, Liao, Wright, and
  Ma}]{ZhaiYangLiaoWrightMa2020}
Zhai Y, Yang Z, Liao Z, Wright J, Ma Y (2020) Complete dictionary learning via
  $\ell^4$-norm maximization over the orthogonal group. Journal of Machine
  Learning Research 21(165):1--68

\end{thebibliography}

\end{document}